\documentclass[11pt,reqno]{amsart}
\usepackage[letterpaper,top=28mm,bottom=27mm,left=28mm,right=28mm,headheight=14pt,headsep=14pt]{geometry}
\usepackage{amsmath,amssymb,amsthm,mathtools,microtype}
\usepackage{graphicx,xcolor,placeins}
\definecolor{inkblue}{HTML}{173550}
\definecolor{teal}{HTML}{006F66}
\usepackage[colorlinks=true,citecolor=teal,linkcolor=inkblue,urlcolor=teal,
 pdftitle={Depth bounds and a nearly complete affine characterization of extinction points in planar curve shortening flow},
 pdfauthor={Baichuan Hu}]{hyperref}
\newtheorem{theorem}{Theorem}[section]
\newtheorem{proposition}[theorem]{Proposition}
\newtheorem{lemma}[theorem]{Lemma}
\newtheorem{corollary}[theorem]{Corollary}
\newtheorem{conjecture}[theorem]{Conjecture}
\theoremstyle{remark}
\newtheorem{remark}[theorem]{Remark}
\newtheorem*{remark*}{Remark}
\DeclareMathOperator{\depth}{depth}
\newcommand{\R}{\mathbb R}
\allowdisplaybreaks[1]
\title[Depth bounds and affine characterization of extinction points]{Depth bounds and a nearly complete\\ affine characterization of extinction points\\ in planar curve shortening flow}
\author{Baichuan Hu}
\address{School of Mathematical Sciences, Peking University, Beijing 100871, P.R. China}
\email{2301110016@pku.edu.cn}
\thanks{The author is especially grateful to his advisor, Dr.\ Xiang Ma, for his constant encouragement and insightful discussions. The author also thanks Dr.\ Dong Zhang, Dr.\ Nan Ye and Dr.\ Qi Sun for their interest and helpful discussions. This research was partially supported by NSFC grant 11831005.}
\begin{document}
\begin{abstract}
Let $\Theta(K)$ be the extinction point of a smooth planar convex body $K$ under the curve shortening flow. Its half-plane depth in $K$ exceeds $1/4$, and this bound is sharp. For weighted flows shrinking to a point, the same bound holds for positive even weights $a(\nu,t)=a(-\nu,t)$. For general weights $0<m\le a\le M$ with $\lambda=M/m$, the optimal lower bound $C_\lambda$ satisfies
\[
 C_\lambda\ge e^{-200\lambda}\quad(\lambda\ge1),\qquad
 C_\lambda<\frac{96}{\lambda}e^{-\lambda/32}\quad(\lambda\ge64).
\]

Set $\mathcal E(K)=\{A^{-1}\Theta(AK):A\in GL(2,\R)\}$. Let $Q(K)$ consist of the midpoints of area-bisecting chords of $K$, and let $\Omega(K)$ be the union of $Q(K)$ and all bounded components of its complement. If $K$ is not centrally symmetric, then
\[
 \operatorname{int}\Omega(K)\setminus Q(K)
 \subseteq\mathcal E(K)\subseteq\operatorname{int}\Omega(K).
\]
In this case $\operatorname{int}\Omega(K)\setminus\mathcal E(K)$ has Hausdorff dimension at most zero. If $\partial K$ is also real analytic, then $\mathcal E(K)=\operatorname{int}\Omega(K)$. For every $K$, $\overline{\mathcal E(K)}=\Omega(K)$. The same conclusions hold for extinction points obtained with smooth positive even weights and point extinction.
\end{abstract}
\maketitle

\section{Introduction and main results}\label{sec:intro}
Under the curve shortening flow (CSF), a smooth embedded closed convex plane curve shrinks to a single point \cite{GH86}. How far inside the initial convex body must this point lie?

This question grew out of the author's joint work with Xiang Ma on the curve shortening flow of spacelike curves in pseudo-Euclidean spaces \cite[Section~5]{HM26}. As long as the orthogonal projection onto a fixed spacelike plane is regular, the projected curve evolves, up to reparametrization, by a weighted planar curve shortening flow (WCSF).

In studying this planar flow with a prescribed smooth weight satisfying $0<m\le a\le M<\infty$, we proved that every smooth embedded closed convex curve shrinks to a single point $\Theta$ in finite time $T$. By the normalized-flow dichotomy of Hu and Ma \cite[Theorem~1.1]{HM26}, the curves $[2(T-t)]^{-1/2}(\Gamma(t)-\Theta)$ remain in a fixed annulus centered at the origin (Appendix~\ref{app:existence}). The radii of this annulus may depend on the flow.

We also found that the extinction point $\Theta$ stays away from the boundary of the initial body $K_0$ when separation is measured by area fractions. Every line through $\Theta$ divides $K_0$ into two parts, each of area at least $c\,|K_0|$, where $c>0$ depends only on $\lambda=M/m$ and is independent of the initial curve. The smallest of these area fractions is the \emph{half-plane depth} of $\Theta$ in $K_0$.

For a planar convex body $K$ and a point $p\in K$, set
\[
 \depth_K(p)=\min_{\xi\in S^1}
   \frac{|K\cap\{z:(z-p)\cdot\xi\ge0\}|}{|K|}.
\]
Here a convex body is a compact convex set with nonempty interior, and $|\cdot|$ denotes area. We write $z=(x,y)$ in Cartesian coordinates. This is the Tukey halfspace depth of the uniform distribution on $K$ \cite{RR99}. It is an affine invariant of the pair $(K,p)$, since $\depth_{AK}(Ap)=\depth_K(p)$ for every invertible affine map $A$.

\subsection{Depth bounds for weighted flows}
Write $\Gamma(t)=\partial K(t)=X(S^1,t)$ for a smooth family of regular embedded closed curves, with initial body $K_0=K(0)$ convex. We take the outward normal $\nu$ and choose the sign of $\kappa$ to be positive on a circle. The evolution equation is
\begin{equation}\label{eq:flow}
 X_t\cdot\nu=-a\kappa,\qquad a>0 .
\end{equation}
The CSF corresponds to $a\equiv1$. The weight along the curve may depend on position, normal direction and time. Smoothness refers to the family of embeddings on compact subintervals of the interval of existence. Unless otherwise specified, the equation holds pointwise and only the product $a\kappa=-X_t\cdot\nu$ is required to be smooth. In particular $a$ need not be continuous where $\kappa=0$.

\smallskip
\noindent\textbf{Even weights.}
We call a weight \emph{even} if it depends only on the outward unit normal and time and satisfies
\[
 a(-\nu,t)=a(\nu,t)\qquad(\nu\in S^1).
\]
Time dependence is allowed throughout. Smoothness of the weight itself will be stated explicitly when needed.

We say that the flow \emph{shrinks to a point} $\Theta$ if $K(t)\to\{\Theta\}$ in Hausdorff distance as $t\uparrow T<\infty$. For the CSF starting from $K$ we write this point as $\Theta(K)$. A change of time $s=mt$ reduces $m\le a\le M$ to $1\le a\le\lambda=M/m$ without changing any trajectory. Let $\mathcal F_\lambda$ be the class of smooth flows satisfying \eqref{eq:flow} with $1\le a\le\lambda$, convex initial body and point extinction, and define
\[
 C_\lambda=\inf_{K(\cdot)\in\mathcal F_\lambda}\depth_{K_0}(\Theta).
\]
In particular, $C_1$ is the optimal constant for the CSF.

In the \href{https://arxiv.org/abs/2612.40253v1}{first version} of this paper, Alexandrov reflection \cite{CG01} gave a depth greater than $1/16$ for the CSF. For general weights we obtained a lower bound using barriers valid for all $1\le a\le\lambda$. How close is this bound to optimal as $\lambda$ grows? An explicit family of shrinking curves gives the upper bound below.

\begin{theorem}[Bounded weights]\label{thm:bounded}
For every flow in $\mathcal F_\lambda$, writing $w_{\min}(K_0)$ for the minimum width, one has
\[
 \overline B_{e^{-96\lambda}w_{\min}(K_0)}(\Theta)\subseteq K_0,
 \qquad \depth_{K_0}(\Theta)\ge e^{-200\lambda}.
\]
For every $\lambda\ge64$,
\[
 e^{-200\lambda}\le C_\lambda<
 \frac{96}{\lambda}e^{-\lambda/32}.
\]
The upper estimate is witnessed by smooth strictly convex homothetic solutions with smooth weights depending only on the normal.
\end{theorem}

Thus $\log(1/C_\lambda)$ grows linearly in $\lambda$ up to constant factors. For the lower bound, a grim reaper controls the horizontal extent of a curve in a strip, and a heat barrier controls the loss of central chord length (Section~\ref{sec:strip}). A one-sided heat ramp then gives an interior disk. An inscribed diamond converts the disk estimate into a depth bound even for very long bodies (Section~\ref{sec:bounds}). Section~\ref{sec:shrinker} gives the explicit shrinkers.

\begin{remark*}[Point extinction]
If the prescribed weight $1\le a\le\lambda$ is not smooth, a solution may fail to extend smoothly while the enclosed area is still positive. For example, a circle of positive radius cannot evolve smoothly across a jump in a prescribed time-dependent weight. If the prescribed weight
$a:\R^2\times S^1\times[0,\infty)\to[1,\lambda]$
is smooth in all variables up to $t=0$, then the maximal flow from every smooth embedded closed convex curve shrinks to a point in finite time (Appendix~\ref{app:existence}, Proposition~\ref{prop:existence}).
\end{remark*}

\subsection{From flat triangles to the sharp quarter bound}
For the CSF, the upper bound $C_1\le1/4$ came from smooth symmetric approximations to increasingly flat isosceles triangles. As the base grows at fixed height, the extinction point approaches the midpoint of the altitude, whose depth in the triangle is $1/4$. This left a factor of four between our two bounds. We conjectured that $1/4$ was optimal.

To test this, we moved the apex horizontally, keeping its projection on the base segment. Applying the inverse stretch to the extinction point gives, in the limit, the midpoint of the vertical area-bisecting chord of the limiting triangle. The limiting depth is minimized precisely when the apex of the limiting triangle projects to the midpoint of the base (Corollary~\ref{cor:triangle}).

The same convergence holds for every smooth planar convex body $K$. Stretch $K$ in any fixed direction, run the CSF and pull the extinction point back. As the stretch factor tends to infinity, the resulting point converges to the midpoint of the area-bisecting chord perpendicular to the stretch. This chord also determines the strip of the limiting Angenent oval (Theorem~\ref{thm:stretch}).

Consider now all these midpoints together.
For $e(\theta)=(\cos\theta,\sin\theta)$ let $v(\theta)=e'(\theta)$ and let $L(\theta)$ be the unique line parallel to $e(\theta)$ bisecting the area of $K$. Denote the midpoint of $K\cap L(\theta)$ by $q_K(\theta)$. Write
\[
 Q(K)=\{q_K(\theta):\theta\in\R/\pi\mathbb Z\},
 \qquad \mathcal M(K)=\operatorname{conv}Q(K).
\]
This midpoint curve is the \emph{bisection envelope} of $K$. Fechtor-Pradines \cite{FP15} studied its geometry and related its winding number to the number of bisectors through a point. Chevallier, Fruchard and V\^{i}lcu \cite{CFV} treated envelopes of sections cutting off a prescribed area fraction.

Comparison with a triangle of equal area gives $\depth_K(p)\ge1/4$ for all $p\in\mathcal M(K)$, with strict inequality for smooth $K$ (Lemma~\ref{lem:bisector-depth}). Thus it suffices to show that $\mathcal M(K(t))$ shrinks by inclusion, for then it contains the extinction point at every earlier time.

We can track each bisecting line by integrating $a\kappa$ over the arcs on either side to compute the rates of area loss. For even weights these rates agree whenever the endpoint normals are opposite.

\begin{theorem}[Even weights]\label{thm:even-quarter}
Suppose the weight in \eqref{eq:flow} is $a(\nu,t)$ with $a(-\nu,t)=a(\nu,t)>0$. Then
\[
 \mathcal M(K(t_2))\subseteq\mathcal M(K(t_1))\quad(0\le t_1<t_2<T).
\]
If the flow shrinks to $\Theta$, then for every $t<T$,
\[
 \Theta\in\mathcal M(K(t)),\qquad \depth_{K(t)}(\Theta)>\tfrac14.
\]
The constant is optimal already for the CSF. In particular $C_1=1/4$.
\end{theorem}

Thus restricting $\mathcal F_\lambda$ to even weights gives the same infimum $1/4$ for every $\lambda\ge1$.

For every $t<T$, the inclusion $\Theta\in\mathcal M(K(t))$ also implies that the distance from $\Theta$ to any supporting line of $K(t)$ exceeds one quarter of the width perpendicular to that line. This bound is sharp even for the CSF (Corollary~\ref{cor:width-quarter}).

\subsection{Beyond the convex hull}
For a smooth convex body $K$, both the quarter bound $\depth_K(p)>1/4$ and the stronger condition $p\in\mathcal M(K)$ are affine-invariant restrictions on a candidate $p$ for $\Theta(K)$. Indeed, an invertible affine map preserves area fractions and midpoints, so $\mathcal M(AK)=A\mathcal M(K)$.

How much information is lost in passing from $Q(K)$ to its convex hull? In the first example of Section~\ref{sec:example}, $Q(K)$ is a deltoid. Its three arcs bow inward between consecutive cusps. Taking the convex hull fills in all three indentations, so the point $p_*$ marked in Figure~\ref{fig:deltoid} satisfies both conditions. Can a stronger affine condition exclude it?

Any affine-invariant condition satisfied by the CSF extinction point must also hold for every point obtained by applying an invertible affine map to $K$, running the CSF and pulling the extinction point back. Since translations cancel, these points form the set
\[
 \mathcal E(K)=\{A^{-1}\Theta(AK):A\in GL(2,\R)\}.
\]
Since $\mathcal E$ itself is affine equivariant, membership in $\mathcal E(K)$ is the strongest possible affine-invariant restriction on the extinction point.

Let $\Omega(K)$ be the union of $Q(K)$ and all bounded components of its complement. For the deltoid, this is the closed region bounded by the three arcs.

Stretch $K$ by a factor $R\ge1$ perpendicular to $L(\theta)$. As $\theta$ varies through a half-turn, the pulled-back extinction point traces a loop. The loop is constant at $R=1$ and converges uniformly to $q_K$ as $R\to\infty$ by \eqref{eq:uniform-stretch}. The nonzero winding number of $q_K$ about each $p\in\operatorname{int}\Omega(K)\setminus Q(K)$ forces the family of loops to pass through $p$ at some finite stretch factor.

\begin{theorem}[Realization by finite stretches for the CSF]\label{thm:realization}
For every smooth planar convex body $K$,
\[
 \operatorname{int}\Omega(K)\setminus Q(K)\subseteq\mathcal E(K),
 \qquad Q(K)\subseteq\overline{\mathcal E(K)}.
\]
\end{theorem}

\subsection{Strict nesting and the common closure}
Can a pulled-back extinction point lie outside $\Omega(K)$? Rotate a line through $p\in\operatorname{int}K$ and record the signed area difference between its two sides. Then $p\notin\Omega(K)$ precisely when this function has exactly two zeros in a full turn, both simple (Lemma~\ref{lem:area-difference}). For smooth positive even weights this difference satisfies a uniformly parabolic equation on compact time intervals while $p$ stays in the interior. Angenent's zero-number theorem then gives the following nesting property (Section~\ref{sec:affine}).

Let $\mathcal E_{\mathrm{ev}}(K)$ be the set of extinction points of flows starting from $K$ with smooth positive even weights and shrinking to a point in finite time. The pullback of the CSF by $A\in GL(2,\R)$ has weight $|A\nu^\perp|^{-2}$, which is smooth, positive and even.

\begin{theorem}[Monotonicity under even weights]\label{thm:nesting}
Let $K(t)$ evolve by WCSF with a smooth positive weight
$a(\nu,t)=a(-\nu,t)$. If $0\le t_1<t_2<T$ and $K(t_1)$ is not centrally
symmetric, then
\[
 \Omega(K(t_2))\subseteq\operatorname{int}\Omega(K(t_1)).
\]
If $K(t_1)$ is centrally symmetric about $c$, then
\[
 \Omega(K(t_2))=\Omega(K(t_1))=\{c\}.
\]

Consequently, for any smooth planar convex body $K$ without central symmetry,
\[
 \mathcal E(K)\subseteq\mathcal E_{\mathrm{ev}}(K)
 \subseteq\operatorname{int}\Omega(K).
\]
If $K$ is centrally symmetric about $c$, then
$\mathcal E(K)=\mathcal E_{\mathrm{ev}}(K)=Q(K)=\Omega(K)=\mathcal M(K)=\{c\}$.
\end{theorem}

Combining Theorems~\ref{thm:realization} and~\ref{thm:nesting} gives the following characterization.

\begin{corollary}[Affine characterization of extinction points]\label{cor:closure}
For every smooth planar convex body $K$ without central symmetry,
\[
 \operatorname{int}\Omega(K)\setminus Q(K)
 \subseteq\mathcal E(K)\subseteq\mathcal E_{\mathrm{ev}}(K)
 \subseteq\operatorname{int}\Omega(K).
\]
In particular, for every smooth planar convex body $K$,
\begin{equation}\label{eq:main-set}
 \overline{\mathcal E(K)}
 =\overline{\mathcal E_{\mathrm{ev}}(K)}
 =\Omega(K),\qquad
 \overline{\operatorname{conv}\mathcal E(K)}=\mathcal M(K).
\end{equation}
\end{corollary}

Thus $\Omega(K)$ is the smallest closed affine-equivariant set containing the CSF extinction point for every $K$. In particular, it excludes $p_*$ in Figure~\ref{fig:deltoid}. If we require the set to be both closed and convex, the smallest choice is $\mathcal M(K)$.

\subsection{Points on the bisection envelope}
For $K$ without central symmetry, Corollary~\ref{cor:closure} gives a complete characterization whenever $Q(K)=\partial\Omega(K)$. In general, an entire arc of $Q(K)$ can lie in the interior of $\Omega(K)$, and even a cusp can occur there (Figure~\ref{fig:five}). At such points the winding number of $q_K$ is undefined.

Suppose only finitely many area bisectors pass through such a point $p$. After a short time under the CSF, $p$ still lies inside $\Omega(K(t))$ and now lies off $Q(K(t))$. Theorem~\ref{thm:realization} then realizes $p$ by a finite stretch of $K(t)$. To pass to the limit as $t\downarrow0$, we need to keep these stretch factors bounded.

Suppose that along a sequence $t_j\downarrow0$ the stretch factors $R_j$ tend to infinity. Passing to a subsequence, we may assume that the stretching directions converge. Write $\sigma=t/R_j$, where $t$ is elapsed time in the stretched flow. At each fixed $0<\sigma<|K|/(2\pi)$, the pulled-back bodies converge to $K$ with two caps, each of area $\pi\sigma$, removed by lines perpendicular to the limiting direction (Section~\ref{sec:clipping}). Fix $\sigma_*$ sufficiently close to $|K|/(2\pi)$ from below and denote the corresponding pulled-back bodies by $C_j$. This limit and a local zero count imply that for large $j$ the area difference of $C_j$ about $p$ has just one simple zero modulo $\pi$. Thus $p\notin\Omega(C_j)$, contradicting Theorem~\ref{thm:nesting} since $p$ is still the extinction point.

\begin{theorem}[Realization at points with finitely many area bisectors]\label{thm:finite}
Let $K$ be a smooth planar convex body without central symmetry. If $p\in\operatorname{int}\Omega(K)$ lies on only finitely many area bisectors of $K$, then $p\in\mathcal E(K)$. Moreover, for every $s>0$,
\[
 \mathcal H^s\bigl(\operatorname{int}\Omega(K)\setminus\mathcal E(K)\bigr)=0,
\]
where $\mathcal H^s$ denotes $s$-dimensional Hausdorff measure.
\end{theorem}

For a body with real analytic boundary, infinitely many area bisectors through a single interior point would force central symmetry about that point. We thus obtain the following consequence.

\begin{corollary}[Complete characterization for real analytic boundaries]\label{cor:analytic}
If $K$ is a planar convex body with real analytic boundary and without central symmetry, then
\[
 \mathcal E(K)=\mathcal E_{\mathrm{ev}}(K)=\operatorname{int}\Omega(K).
\]
\end{corollary}

We conjecture that the finiteness assumption in Theorem~\ref{thm:finite} can be removed.

\begin{conjecture}\label{conj:interior}
For every smooth planar convex body $K$ without central symmetry,
\[
 \mathcal E(K)=\operatorname{int}\Omega(K).
\]
\end{conjecture}

\section{Convexity, area, and comparison}\label{sec:prelim}

We keep the pointwise interpretation of \eqref{eq:flow}. In particular, the following argument does not differentiate the weight. We write $\mathcal K(\tau)=K(T-\tau)$ for the body at remaining time $\tau$.

\begin{lemma}\label{lem:convex}
A smooth WCSF from an embedded closed convex curve stays convex and its enclosed bodies are nested. For $1\le a\le\lambda$,
\begin{equation}\label{eq:area}
 -\frac{d}{dt}|K(t)|=\int_{\partial K(t)} a\kappa\,ds\in[2\pi,2\pi\lambda].
\end{equation}
If the flow shrinks to a point at time $T$, then
\begin{equation}\label{eq:timearea}
 2\pi\tau\le|\mathcal K(\tau)|\le2\pi\lambda\tau.
\end{equation}
\end{lemma}

\begin{proof}
We adapt the convex hull argument of Minar\v{c}\'ik and Bene\v{s} \cite[proof of Proposition~3.5]{MB20}. Choose a parametrization with no tangential velocity. Then $X_t=a\,\partial_s^2 X$, where the time derivative is taken at fixed parameter and $\partial_s$ denotes arclength differentiation along each time slice. For every unit vector $n$ the maximum of $X\cdot n$ is nonincreasing, by evaluating the equation at maximizing points. Thus the convex hulls $H(t)$ of the curves are nested. Write
\[
 d(z,t)=\operatorname{dist}(z,\partial H(t))
  =\min_{|n|=1}\{h_{H(t)}(n)-z\cdot n\}\quad(z\in H(t)),
 \qquad D(t)=\max_{u\in S^1} d(X(u,t),t),
\]
where $h_{H(t)}$ is the support function. On each compact time interval $[0,S]$ the embeddings, the support functions and $D$ are uniformly Lipschitz in time.

Choose a common tubular radius $r>0$ on $[0,S]$, small enough that every curve has interior tangent disks of radius $r$. Suppose $0<D(t)<r$ and take a maximizer $P$ and a closest point $Q\in\partial H(t)$. The disk of radius $D(t)$ centered at $P$ lies in $H(t)$, so $n=(Q-P)/D(t)$ is a supporting normal at $Q$. If $Q$ belonged to the curve, tubular injectivity at $Q$ would exclude $P$. Thus $Q$ lies inside a straight face of $H(t)$ with endpoints on the curve. Interpolation of the interior tangent disks at the endpoints places the disk of radius $r$ centered at $Z-rn$ in $H(t)$ for every $Z$ on the face. Projecting onto that face now gives $d(z,t)=h_{H(t)}(n)-z\cdot n$ near $P$. In particular $X\cdot n$ has a local minimum at $P$, and $X_t\cdot n\ge0$ there.

For $h\downarrow0$ choose a maximizing parameter $u(h)$ at $t+h$. Along a subsequence realizing the upper right derivative it converges to a maximizing parameter at $t$. Using the preceding affine formula at its limit and $d(\cdot,t+h)\le d(\cdot,t)$ on $H(t+h)$ gives
\[
 D(t+h)-D(t)\le -[X(u(h),t+h)-X(u(h),t)]\cdot n.
\]
Thus $D$ is nonincreasing wherever $0<D<r$. Since $D(0)=0$, it vanishes throughout. The curve is therefore the boundary of its convex hull. Area transport and total turning $2\pi$ give \eqref{eq:area}, and integration gives \eqref{eq:timearea}.
\end{proof}

\begin{lemma}\label{lem:width}
If the minimum width of a convex body is one and is attained vertically, there is a vertical chord of length one. Writing $D$ and $A$ for the horizontal width and area of the body, respectively, we have $1\le D\le 2A$ and $A\le D$. Vertical chord length is concave on the horizontal projection.
\end{lemma}
\begin{proof}
Let $I_+,I_-$ be the horizontal projections of the top and bottom support faces. The right and left derivatives at zero of the width in direction $(\sin\theta,\cos\theta)$ are $\max I_+-\min I_-$ and $\min I_+-\max I_-$, respectively. Indeed a right derivative of a maximum is the largest derivative on the maximizing set, by compactness, and a left derivative is the smallest. Minimality gives $I_+\cap I_-\ne\varnothing$. Join the resulting chord to a leftmost and a rightmost point to get two triangles of combined area $D/2$. The other inequalities follow from the bounding box and minimum width. Subtracting the convex lower graph from the concave upper graph gives the last assertion.
\end{proof}

On an upper graph $y=U(x,t)$ equation \eqref{eq:flow} reads
\begin{equation}\label{eq:graph}
 U_t=\frac{a}{1+U_x^2}U_{xx},\qquad U_{xx}\le0.
\end{equation}

\begin{lemma}[Comparison]\label{lem:comparison}
\leavevmode
\begin{enumerate}
\item[\rm(i)] Suppose smooth convex boundaries move with inward speeds $a_i\kappa_i$ and $a_o\kappa_o$, where the inner body is compact, the outer body may be unbounded, and $\sup a_o\le\inf a_i$ at each time. Initial containment persists, as does strict containment.
\item[\rm(ii)] On a fixed compact interval, let $u,v$ be concave graphs, smooth at positive times and continuous up to the parabolic boundary. If $u_t\le Au_{xx}$ and $v_t\ge Bv_{xx}$ with bounded $A\ge B>0$ uniformly positive, the ordering $u\le v$ on the parabolic boundary persists inside.
\end{enumerate}
\end{lemma}
\begin{proof}
For (i), offset the inner boundary inward by $d=\varepsilon e^{Ct}$. On a compact time interval $[0,S]$ choose $C>2\sup_{S^1\times[0,S]}(a_i\kappa_i^2)$ and then $\varepsilon$ small enough that the offsets are smooth and $d\kappa_i<1/2$. Their curvature is $\widehat\kappa=\kappa_i/(1-d\kappa_i)$ and their speed is $a_i\kappa_i+d'>a_i\widehat\kappa$. At a first contact $\widehat\kappa\ge\kappa_o$, contradicting the required ordering of normal velocities. Let $\varepsilon\downarrow0$. For strict containment apply the same argument to all sufficiently small fixed translates of the inner flow with their transported weights. For (ii) the difference satisfies $(u-v)_t\le A(u-v)_{xx}+(A-B)v_{xx}\le A(u-v)_{xx}$. The weak maximum principle applies.
\end{proof}

\section{Estimates in a strip}\label{sec:strip}
We now develop two estimates used both for the general depth bound and for the limit of long curves. The first bounds both horizontal reaches from below in terms of the remaining time and the strip width. The second controls the \emph{relative} loss of length of the vertical chord through the extinction point. This distinction matters when the initial chord is much shorter than the width of the strip.

Throughout this section, let $K(\cdot)\in\mathcal F_\lambda$, so $1\le a\le\lambda$, and translate the extinction point to the origin. By nesting, $0\in\mathcal K(\tau)$ for $0<\tau\le T$. Fix $0<\tau_0\le T$ and suppose $\mathcal K(\tau_0)$ lies in the strip $\ell\le y\le u$ of width $W=u-\ell>0$. For $0<\tau\le\tau_0$ write $[-L(\tau),R(\tau)]$ for the horizontal projection of $\mathcal K(\tau)$, and $f(x,\tau)$ and $g(x,\tau)$ for its upper and lower graphs. Set $h(x,\tau)=f(x,\tau)-g(x,\tau)$. The barrier diagrams are schematic, with $\mathcal K_\tau$ denoting $\mathcal K(\tau)$.

\begin{figure}[!htbp]
\centering
\includegraphics[width=.825\linewidth]{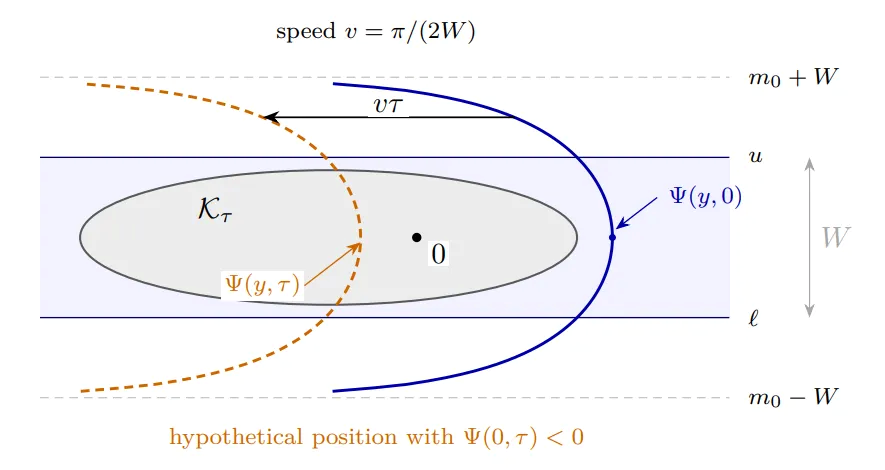}
\caption{The grim reaper translates to the left by $v\tau$. The dashed curve shows the hypothetical position with $\Psi(0,\tau)<0$, which comparison rules out.}
\label{fig:grim-reaper}
\end{figure}

\begin{lemma}[Horizontal reach]\label{lem:reach}
For $0<\tau\le\tau_0$,
\[
 \min\{L(\tau),R(\tau)\}\ge \frac{\pi\tau}{2W}-\frac{\log2}{\pi}W.
\]
\end{lemma}
\begin{proof}
Set $m_0=(u+\ell)/2$, $v=\pi/(2W)$, $\beta=R(\tau)+W(\log2)/\pi$. In elapsed time $s$ the grim reaper
\[
 x=\Psi(y,s)=\beta-vs+v^{-1}\log\cos(v(y-m_0)),\qquad |y-m_0|<W,
\]
satisfies $\Psi_s=\Psi_{yy}/(1+\Psi_y^2)=-v$. At $s=0$ it lies to the right of $\mathcal K(\tau)$, since the logarithmic term is at least $-W(\log2)/\pi$ on $|y-m_0|\le W/2$. By Lemma~\ref{lem:comparison}(i) it stays to the right of $\mathcal K(\tau-s)$ (Figure~\ref{fig:grim-reaper}). Thus $0\le\Psi(0,\tau)\le\beta-v\tau$. Reflecting the argument gives the other estimate.
\end{proof}

For both heat barriers let $P(x,0)=x_+=\max(x,0)$ and
\[
 G(x,s)=\frac{e^{-x^2/(4s)}}{\sqrt{4\pi s}},
 \qquad P(x,s)=\int_0^\infty zG(x-z,s)\,dz\qquad(s>0).
\]
Integration by parts gives $P=x\int_{-\infty}^x G(y,s)\,dy+2sG(x,s)$, so $0\le P_x\le1$ and $P_s=P_{xx}=G$. Also $P(x,s)-P(-x,s)=x$, whence
\begin{equation}\label{eq:heat}
 0\le P(x,s)-x_+=P(-|x|,s)\le P(0,s)=\sqrt{s/\pi}.
\end{equation}

\begin{figure}[!htbp]
\centering
\includegraphics[trim=0 0 0 4.4bp,clip,width=.952\linewidth]{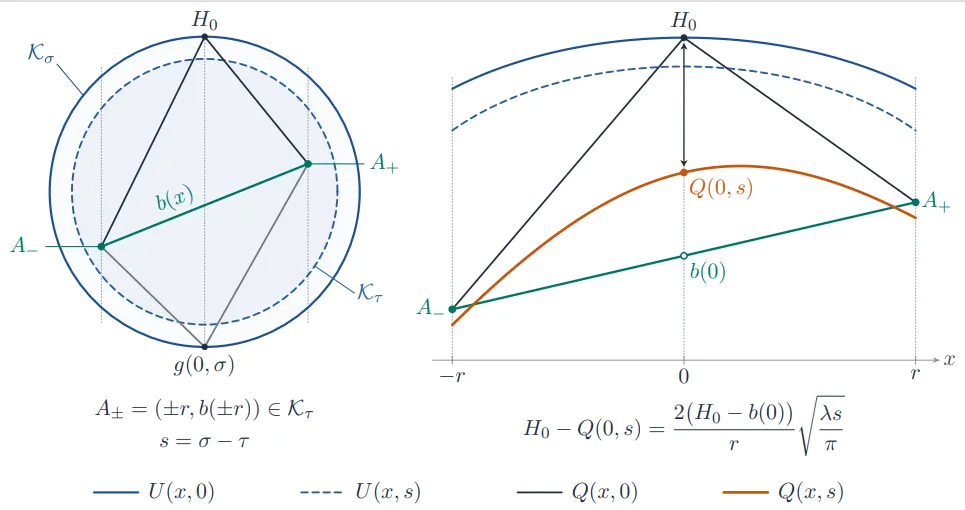}
\caption{The heat-cone barrier at $s=\sigma-\tau$. The segment $A_-A_+$ lies in both bodies (left). The drop of the upper graph at $x=0$ is at most the drop of the cone under heat evolution (right).}
\label{fig:heat-cone}
\end{figure}

\begin{lemma}[Relative heat-cone estimate]\label{lem:cone}
Let $r>0$. If $0<\tau\le\sigma\le\tau_0$ and $[-r,r]$ lies strictly inside the horizontal projection of $\mathcal K(\tau)$, then
\begin{equation}\label{eq:cone}
 0\le h(0,\sigma)-h(0,\tau)
 \le \frac{2h(0,\sigma)}{r}\sqrt{\frac{\lambda(\sigma-\tau)}{\pi}}.
\end{equation}
\end{lemma}
\begin{proof}
Choose points $A_\pm\in\mathcal K(\tau)$ with $x$-coordinates $\pm r$ and let $y=b(x)$ be the line through them. By nesting, the segment $A_-A_+$ stays in $\mathcal K(\sigma-s)$ for $0\le s\le\sigma-\tau$ (Figure~\ref{fig:heat-cone}). Put $U(x,s)=f(x,\sigma-s)$ and $H_0=U(0,0)$. By concavity and \eqref{eq:graph}, $U_s\ge\lambda U_{xx}$. On $[-r,r]$ the cone joining $(0,H_0)$ to $(\pm r,b(\pm r))$ lies below $U(x,0)$. Its heat evolution on the line is
\[
 Q(x,s)=b(x)+(H_0-b(0))
 \left(1-\frac{P(x,\lambda s)+P(-x,\lambda s)}{r}\right).
\]
As $Q_s=\lambda Q_{xx}\le0$, one has $Q(\pm r,s)\le b(\pm r)\le U(\pm r,s)$. By Lemma~\ref{lem:comparison}(ii), $Q\le U$. Evaluating at $x=0$ gives
\[
 f(0,\sigma)-f(0,\tau)\le
 \frac{2(f(0,\sigma)-b(0))}{r}\sqrt{\frac{\lambda(\sigma-\tau)}{\pi}}.
\]
Adding the same estimate for $-g$ with base $-b$ cancels $b(0)$. The other inequality follows from nesting.
\end{proof}

\begin{proposition}[Relative loss of chord length]\label{prop:loss}
For $W^2\le\tau\le\sigma\le\tau_0$,
\[
 0\le h(0,\sigma)-h(0,\tau)<4W\sqrt{\lambda/\tau}\,h(0,\sigma).
\]
\end{proposition}
\begin{proof}
If $\sigma\le2\tau$, then both reaches at $\tau$ exceed $7\tau/(6W)$ by Lemma~\ref{lem:reach}, since $\pi/2-(\log 2)/\pi>7/6$. Using this radius in \eqref{eq:cone} gives an upper bound of
\[
 \frac{12}{7\sqrt\pi}W\sqrt{\lambda/\tau}\,h(0,\sigma)
 < W\sqrt{\lambda/\tau}\,h(0,\sigma).
\]
Sum over the steps from $2^j\tau$ to $\min(2^{j+1}\tau,\sigma)$ for $2^j\tau<\sigma$. All lengths are bounded by $h(0,\sigma)$, and $\sum_{j\ge0}2^{-j/2}=2+\sqrt2<4$.
\end{proof}

\section{Depth under bounded weights}\label{sec:bounds}

We prove the lower bounds in Theorem~\ref{thm:bounded}. The extinction point is at the origin and
$1\le a\le\lambda$. A bound for the horizontal reach on just one side will
give a lower bound for the support height in the vertical direction. The
main step is to find a suitable time for each direction before too little
of the lifetime remains.

\subsection{A one-sided heat ramp}

\begin{lemma}[One-sided heat ramp]\label{lem:ramp}
In any orthonormal frame centered at the origin, if $0<\tau\le T$ and
$\mathcal K(\tau)\subset\{x\le R\}$, then
\begin{equation}\label{eq:bd-ramp}
 \max_{\mathcal K(\tau)} y\ \ge\
 \frac{\sqrt{\tau}}{2e\sqrt{2\pi}}\,e^{-R^2/\tau}.
\end{equation}
In particular, if $\mathcal K(\tau)\subset\overline B_R(0)$, it contains
the closed disk about zero of radius given by the right-hand side.
\end{lemma}

\begin{figure}[!htbp]
\centering
\includegraphics[width=.785\linewidth]{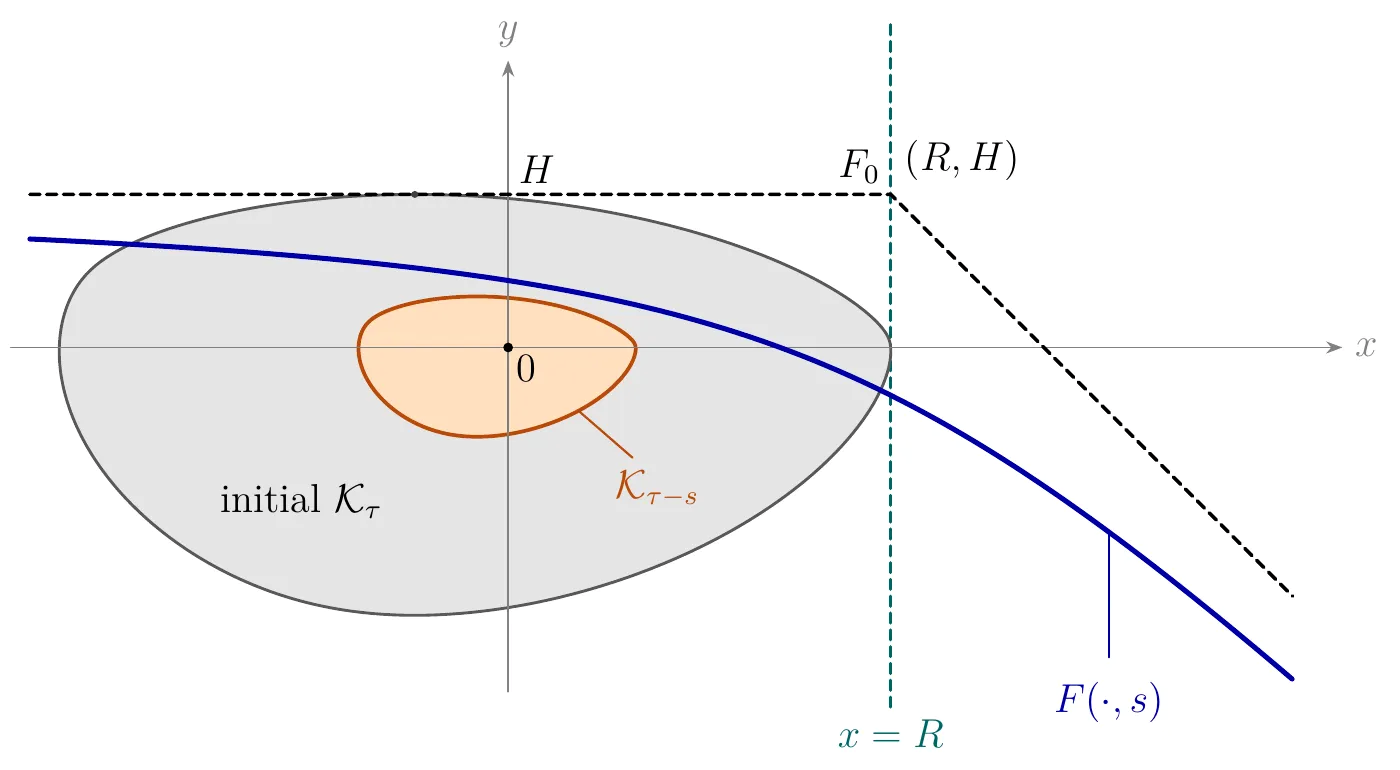}
\caption{The dashed ramp $F_0$ lies above $\mathcal K(\tau)$. Its heat evolution $F(\cdot,s)$ may cross the initial body but stays above $\mathcal K(\tau-s)$.}
\label{fig:heat-ramp}
\end{figure}

\begin{proof}
Write $H=\max_{\mathcal K(\tau)}y$. The initial ramp $F_0(x)=H-(x-R)_+$ lies above
$\mathcal K(\tau)$ (Figure~\ref{fig:heat-ramp}). Evolve it by the heat equation with diffusivity $1/2$,
so that $F(x,s)=H-P(x-R,s/2)$. For $s>0$, $-1\le F_x\le0$ and $F_{xx}<0$,
whence
\[
 F_s=\frac{a_F}{1+F_x^2}F_{xx},\qquad
 a_F=\frac{1+F_x^2}{2}\le 1\le a .
\]
Thus $\mathcal K(\tau-s)$ lies below $F(\cdot,s)$ for $0\le s<\tau$.
Indeed, $F(x,s+\varepsilon)+\sqrt{\varepsilon/(2\pi)}$ is smooth and
dominates the initial ramp at $s=0$ by the bound for $P(x,s)-x_+$.
Apply Lemma~\ref{lem:comparison} and let $\varepsilon\downarrow0$.

At extinction $F(0,\tau)\ge0$, so
\[
 H\ge P(-R,\tau/2)
 =\frac{1}{\sqrt{2\pi\tau}}\int_0^\infty
     z\,e^{-(R+z)^2/(2\tau)}\,dz .
\]
Restricting to $0\le z\le\sqrt\tau$ and using
$(R+z)^2\le2R^2+2\tau$ gives \eqref{eq:bd-ramp}. Under the disk
hypothesis this holds in every direction.
\end{proof}

\FloatBarrier
\subsection{A common time slice}

Divide lengths by $w_{\min}(K_0)$ and time by its square.
The initial body $K=\mathcal K(T)$ now has minimum width one.
Choose a frame in which this width is vertical, and set
$D=L(T)+R(T)$ and $A=|K|$. By Lemma~\ref{lem:width} and the area law,
\begin{equation}\label{eq:bd-scale}
 1\le D\le 2A,\qquad A\le D,\qquad
 \frac{A}{2\pi\lambda}\le T\le\frac{A}{2\pi}.
\end{equation}
All slices lie in the same strip of width one.

If $A\ge4\lambda$, Lemma~\ref{lem:reach} gives
$\min\{L(T),R(T)\}\ge A/(4\lambda)-(\log 2)/\pi$. Hence
\begin{equation}\label{eq:bd-extremes}
 \frac{\min\{L(T),R(T)\}}{D}
 \ge\frac{1}{8\lambda}-\frac{\log 2}{2\pi A}
 \ge\frac{1}{16\lambda}.
\end{equation}
There is a vertical chord of length one by Lemma~\ref{lem:width}.
Joining it to the horizontal extreme on the other side of the origin
gives $h(0,T)\ge\min\{L(T),R(T)\}/D$.

For arbitrary $A$, put $\tau_*=\min\{T,64\lambda\}$ and denote the
horizontal width of $\mathcal K(\tau_*)$ by $D_*$. If $\tau_*=T$, then
$D_*\le2A\le4\pi\lambda\tau_*$. Otherwise
$A\ge2\pi T>4\lambda$ and Proposition~\ref{prop:loss} gives
\[
 h(0,\tau_*)\ge
 \left(1-4\sqrt{\lambda/\tau_*}\right)h(0,T)
 \ge\frac{1}{32\lambda}.
\]
Joining the central chord to the two horizontal extremes gives
$D_* h(0,\tau_*)/2\le|\mathcal K(\tau_*)|\le2\pi\lambda\tau_*$.
Thus in both cases $D_*\le128\pi\lambda^2\tau_*$. Since
$\tau_*\ge 1/(4\pi\lambda)$ and the vertical width is at most one,
$\operatorname{diam}\mathcal K(\tau_*)\le D_*+1\le512\lambda^2\tau_*$.
In particular,
\begin{equation}\label{eq:bd-common}
 \frac1{16\lambda}\le\tau_*\le64\lambda,\qquad
 \frac{(\operatorname{diam}\mathcal K(\tau_*))^2}{\tau_*}
 \le 2^{24}\lambda^5 .
\end{equation}

\subsection{Directional estimates}

Applying Lemma~\ref{lem:ramp} directly with the diameter bound in \eqref{eq:bd-common} would give an exponential factor $e^{-2^{24}\lambda^5}$. To obtain an exponent linear in $\lambda$, we choose a time separately for each direction and control just one horizontal reach. Nesting will then give a common estimate at $\tau_*$.

Rotate the frame freely about the origin and use $L,R,h$ in the new coordinates. We keep the same $\tau_*$ for all frames.

\begin{lemma}\label{lem:bd-short}
In each frame there is a remaining time $\tau$, possibly depending on direction, with
\[
 (16\lambda)^{-21}\le\tau\le\tau_*,
 \qquad \min\{L(\tau),R(\tau)\}\le8\sqrt{\lambda\tau}.
\]
\end{lemma}

\begin{proof}
Set $\eta=(16\lambda)^{-21}$, $\tau_k=4^{-k}\tau_*$ and let $N$ be
the largest index with $\tau_N\ge\eta$. By \eqref{eq:bd-common} this
index exists and $\eta\le\tau_N<4\eta$. Suppose both reaches exceed
$8\sqrt{\lambda\tau_k}$ for every $0\le k\le N$.

Write $h_k=h(0,\tau_k)$ and let $d$ be the horizontal width of
$\mathcal K(\tau_0)$. A longest vertical chord has length at least
$|\mathcal K(\tau_0)|/d$. Interpolating to the opposite horizontal
extreme as above and using \eqref{eq:bd-common}, we obtain
\[
 h_0\ge\frac{8\sqrt{\lambda\tau_0}\,|\mathcal K(\tau_0)|}{d^2}
 \ge \frac{\pi\sqrt{\lambda\tau_0}}{(16\lambda)^5}.
\]
For $1\le k\le N$, apply Lemma~\ref{lem:cone} with
$r=8\sqrt{\lambda\tau_k}$ and $\sigma=4\tau_k$. It gives
\[
 h_k\ge\left(1-\frac{\sqrt3}{4\sqrt\pi}\right)h_{k-1}
 >\frac34h_{k-1}.
\]
Consequently $h_k^2/\sqrt{\tau_k}$ increases, since $2(3/4)^2>1$.
Yet at $\tau_N$ the triangles from the central chord to the two
horizontal extremes give
\[
 8\sqrt{\lambda\tau_N}\,h_N\le|\mathcal K(\tau_N)|\le2\pi\lambda\tau_N,
 \qquad h_N<\sqrt{\lambda\tau_N}.
\]
It follows that
\[
 \lambda\sqrt{\tau_N}>
 \frac{h_N^2}{\sqrt{\tau_N}}\ge
 \frac{h_0^2}{\sqrt{\tau_0}}\ge
 \frac{\pi^2\lambda\sqrt{\tau_0}}{(16\lambda)^{10}}.
\]
Squaring after division by $\lambda$ gives
$\tau_N>\pi^4\tau_0/(16\lambda)^{20}\ge\pi^4\eta>4\eta$,
a contradiction.
\end{proof}

For any upward direction choose $\tau$ by Lemma~\ref{lem:bd-short}
and orient the horizontal axis so that $R(\tau)\le8\sqrt{\lambda\tau}$.
Nesting and Lemma~\ref{lem:ramp} yield
\[
 \max_{\mathcal K(\tau_*)}y
 \ge \max_{\mathcal K(\tau)}y
 \ge\frac{\sqrt{\tau}}{2e\sqrt{2\pi}}e^{-64\lambda}
 \ge\frac{e^{-64\lambda}}{(16\lambda)^{23/2}}
 \ge e^{-96\lambda}.
\]
Indeed $2e\sqrt{2\pi}<16$ and
$\tfrac{23}{2}\log(16\lambda)\le46\lambda\log2<32\lambda$.
Although the chosen time depends on the direction, the estimate at
$\tau_*$ is uniform. Intersecting the supporting half-planes gives
\begin{equation}\label{eq:bd-ball}
 \overline B_\delta(0)\subseteq\mathcal K(\tau_*)\subseteq K,
 \qquad \delta=e^{-96\lambda}.
\end{equation}

\subsection{From support heights to depth}

\begin{proof}[Proof of the lower bounds in Theorem~\ref{thm:bounded}]
Return to the minimum-width frame. The disk in \eqref{eq:bd-ball}
alone could occupy an arbitrarily small fraction of a long body.
We use the horizontal reaches to inscribe a centrally symmetric
diamond whose area grows with $D$.

Put $x_0=D\delta/(16\lambda)$. We have $B_\pm=(0,\pm\delta)\in K$
and claim that $(\pm x_0,0)\in K$ as well. If $A<4\lambda$, then
$D\le2A<8\lambda$ and $x_0<\delta/2$, so \eqref{eq:bd-ball} suffices.
Otherwise let $P=(x_P,y_P)$ be either horizontal extreme $P_-$ or $P_+$ of $K$.
By \eqref{eq:bd-extremes}, $|x_P|\ge D/(16\lambda)$. Join $P$ to
$B_-$ if $y_P\ge0$ and to $B_+$ otherwise, as in Figure~\ref{fig:bd-diamond}.
The horizontal intercept $(x,0)$ satisfies
\[
 x=\frac{\delta x_P}{\delta+|y_P|},\qquad
 |x|\ge\delta |x_P|\ge x_0 ,
\]
since the endpoint heights differ by at most one. Writing $x_-$ and $x_+$ for the two intercepts, we obtain
$x_-\le -x_0$ and $x_+\ge x_0$. This proves the claim by convexity.

\begin{figure}[htbp]
\centering
\includegraphics{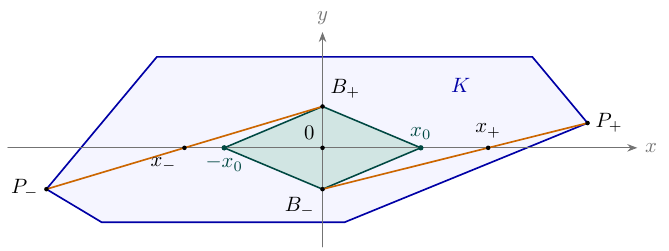}
\caption{The two intercepts satisfy $x_-\le-x_0$ and $x_+\ge x_0$.
The shaded diamond is centered at the extinction point. Its dimensions
are exaggerated for clarity.}
\label{fig:bd-diamond}
\end{figure}

The diamond with vertices $B_\pm$ and $(\pm x_0,0)$ has area $2x_0\delta$.
Each half-plane through zero contains half its area. Since $A\le D$,
\[
 \depth_K(0)\ge\frac{x_0\delta}{A}
 \ge\frac{\delta^2}{16\lambda}\ge e^{-200\lambda}.
\]
Depth is invariant under the normalization, and undoing the scaling
in \eqref{eq:bd-ball} gives the asserted disk.
\end{proof}

\section{An explicit shrinker for bounded weights}\label{sec:shrinker}

The exponential loss in the depth estimate already occurs for a smooth
weight depending only on the normal. We choose a support function that
is exponentially small in one direction and then recover the weight
from the equation for a homothetic solution.

\begin{proposition}\label{prop:shrinker}
For every $\lambda\ge64$ there are a smooth strictly convex body $K$
and a smooth angular weight $1\le a\le\lambda$ for which
$K(t)=\sqrt{1-4t}\,K$, $0\le t<1/4$, evolves by WCSF and
\[
  C_\lambda\le\depth_K(0)<\frac{96}{\lambda}e^{-\lambda/32}.
\]
\end{proposition}

\begin{proof}
Write $\nu=v(\theta)=(-\sin\theta,\cos\theta)$, so that $\theta=0$ corresponds to the upward normal. A positive smooth $2\pi$-periodic
function $H$ with $H+H''>0$ parametrizes a strictly convex curve by
$H\nu+H'\nu'$. Under the stated homothety its inward speed is
$2H/\sqrt{1-4t}$ and its radius of curvature is
$\sqrt{1-4t}\,(H+H'')$. Thus the required weight is
\[
  a(\nu)=2H(H+H'').
\]
Put $\varepsilon=e^{-\lambda/32}$ and choose
\[
  D=\varepsilon^2+2-2\cos\theta,\qquad
  \ell=2+\log(D/\varepsilon^2),\qquad H=\sqrt{D\ell}.
\]
The identity $HH'=(\ell+1)\sin\theta$ gives
\begin{equation}\label{eq:shrinker-weight}
 \frac a2=H(H+H'')=(2+\varepsilon^2)\ell-(\ell-1)\cos\theta
              -\left(\ell+\frac1\ell\right)\frac{\sin^2\theta}{D}.
\end{equation}
Since $\sin^2\theta/D\le(1+\cos\theta)/2\le1$ and
$2\le\ell\le2+\log(1+4e^{\lambda/16})\le4+\lambda/16$, we obtain
\[
 \frac a2\ge 2\ell-(\ell-1)-\left(\ell+\frac1\ell\right)
          =1-\frac1\ell\ge\frac12,\qquad
 \frac a2\le4\ell\le16+\frac\lambda4\le\frac\lambda2.
\]
In particular $H+H''>0$. On the semicircle $\cos\theta\le0$,
the fraction in \eqref{eq:shrinker-weight} is at most $1/2$
and $\ell\ge2+\lambda/16$. Hence
\[
  \frac a2\ge\frac32\ell-\frac1{2\ell}\ge\frac{3\lambda}{32},
  \qquad
  |K|=\frac14\int_0^{2\pi}a\,d\theta\ge\frac{3\pi\lambda}{64}.
\]

It remains to bound the cap above the extinction point.
We have $H(0)=\sqrt2\,\varepsilon$ and
$H(\pm\varepsilon)\le\sqrt{2(2+\log2)}\,\varepsilon
\le\sqrt6\,\varepsilon$, since $2-2\cos\varepsilon\le\varepsilon^2$.
The three supporting lines with these normals imply that every
$(x,y)\in K$ with $y\ge0$ satisfies
\[
  0\le y\le\sqrt2\,\varepsilon,\qquad
  |x|\le H(\varepsilon)/\sin\varepsilon\le2\sqrt6.
\]
Consequently
\[
  \depth_K(0)\le\frac{|K\cap\{y\ge0\}|}{|K|}
   \le\frac{8\sqrt3\,\varepsilon}{3\pi\lambda/64}
   <\frac{96}{\lambda}e^{-\lambda/32}.
\]
This proves the upper bound in Theorem~\ref{thm:bounded}.
\end{proof}

\section{Stretching limits for the CSF}\label{sec:stretch}
\begin{samepage}
The study of flat triangles leads to two limits as the horizontal stretch factor tends to infinity.

\smallskip
\noindent\textbf{Fixed remaining time $\boldsymbol{T_j-t=\tau}$.}
After horizontal translation, the stretched flows converge to the Angenent oval in the strip determined by the vertical area bisector (Theorem~\ref{thm:stretch}).

\smallskip
\noindent\textbf{Fixed fraction of the lifetime $\boldsymbol{t/T_j=s}$.}
After undoing the stretch, we obtain in the limit the initial body with two caps of equal area removed (Lemma~\ref{lem:clip}).
\end{samepage}

\subsection{The strip limit without reflection symmetry}
We allow general limiting bodies. In particular, the limit after horizontal compression may have corners. All flows in the sequence start from smooth convex curves.

\begin{theorem}[Strip limit without reflection symmetry]\label{thm:stretch}
Let $K_j(t)$ be smooth convex curve shortening flows with initial bodies contained in $0\le y\le1$, extinction times $T_j$ and extinction points $\Theta_j=(\xi_j,\eta_j)$. Suppose $D_j\to\infty$ and
\[
 B_j=\{(x/D_j,y):(x,y)\in K_j(0)\}\longrightarrow B
\]
in Hausdorff distance, where $B$ is a convex body with nonempty interior. Let $x=m$ be the unique vertical line bisecting the area of $B$. Write
\[
 B\cap\{x=m\}=\{m\}\times[b,u],\qquad w=u-b>0,\qquad c=(b+u)/2.
\]
Then $(\xi_j/D_j,\eta_j)\to(m,c)$. In the original spatial scale put
\[
 \mathcal L_j(\tau)=K_j(T_j-\tau)-(\xi_j,0).
\]
On compact subintervals of $0<\tau<\infty$, the boundaries converge smoothly up to reparametrization to the boundaries of
\begin{equation}
 \mathcal A(\tau)=\left\{(x,y)\in\R\times[b,u]:
 \cosh\frac{\pi x}{w}\le e^{\pi^2\tau/w^2}
                    \cos\frac{\pi(y-c)}{w}\right\}.
 \label{eq:oval}
\end{equation}

\end{theorem}
\begin{figure}[!htb]
\centering
\includegraphics{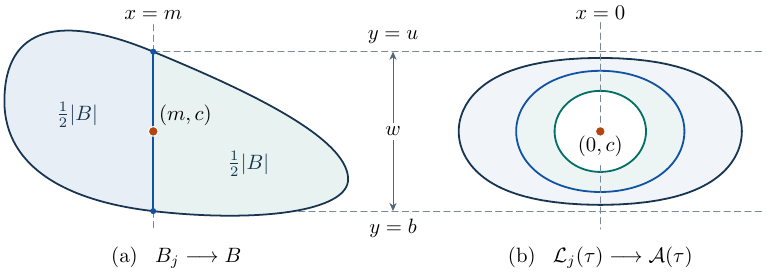}
\caption{The area-bisecting chord of $B$ in (a) determines the strip in (b). The outer Angenent ovals correspond to larger remaining times $\tau$.}
\label{fig:strip-limit}
\end{figure}
\begin{proof}
\emph{The horizontal coordinate.}
We apply Lemma~\ref{lem:reach} and Proposition~\ref{prop:loss} with $W=\lambda=1$. The additional vertical translation by $-\eta_j$ used to center the extinction point in Section~\ref{sec:strip} affects neither horizontal reaches nor vertical chord lengths. Write $[-L_j(\tau),R_j(\tau)]$ for the horizontal projection of $\mathcal L_j(\tau)$. For $\tau\ge1$ the grim reaper estimate gives
\[
 \min(L_j(\tau),R_j(\tau))\ge \frac{\pi\tau}{2}-\frac{\log 2}{\pi}\ge\tau.
\]
Let $f_j,g_j$ be the upper and lower boundary graphs in these coordinates. Concavity of $f_j$, convexity of $g_j$ and the unit strip bound give $|f_{j,x}(0,\tau)|,|g_{j,x}(0,\tau)|\le1/\tau$ by comparison with secant slopes. Hence the turning of the left arc satisfies
\[
 \omega_j^-(\tau)=\pi+\arctan g_{j,x}(0,\tau)-\arctan f_{j,x}(0,\tau),
 \qquad |\omega_j^-(\tau)-\pi|\le2/\tau .
\]
The line $x=\xi_j$ is fixed in time. With $\tau$ increasing backwards, area transport gives
\[
 \frac{d}{d\tau}|\mathcal L_j(\tau)\cap\{x\le0\}|=\omega_j^-(\tau),
 \qquad \frac{d}{d\tau}|\mathcal L_j(\tau)|=2\pi .
\]
Both areas tend to zero as $\tau\downarrow0$. Integration, using $|\omega_j^--\pi|\le\pi$ for $0<\tau<1$, gives for $T_j\ge1$
\begin{equation}
 \left||K_j(0)\cap\{x\le\xi_j\}|-\tfrac12|K_j(0)|\right|
 \le \pi+2\log T_j .\label{eq:balance}
\end{equation}
Since $2\pi T_j=D_j|B_j|\to\infty$, division by $D_j$ gives $\xi_j/D_j\to m$ by continuity of cap areas and uniqueness of the vertical area bisector.

As Figure~\ref{fig:strip-limit} illustrates, the compression by $D_j$ is used only to describe the initial bodies and the limiting position of the marked point. For the flow limit we translate horizontally by the actual extinction coordinate, keeping the length and time scales unchanged. The center chosen for the stretch need not have that coordinate.

\emph{The surviving chord.} The upper and lower boundary graphs of $B_j$ converge locally uniformly in the interior of the projection of $B$. Indeed, on each smaller interval they have a common slope bound by convexity, and Hausdorff convergence identifies the limits. Thus, for bounded $x$, $f_j(x,T_j)\to u$ and $g_j(x,T_j)\to b$ uniformly. Write $h_j(\tau)=f_j(0,\tau)-g_j(0,\tau)$. In particular $h_j(T_j)\to w$. The relative chord estimate gives
\begin{equation}
 h_j(S)\ge (1-4/\sqrt S)\,h_j(T_j),\qquad 1\le S\le T_j .
 \label{eq:chord}
\end{equation}

\emph{Compactness.} Fix $0<\tau_1<\tau_2$ and $S>\max\{64,2\tau_2\}$. For large $j$, $h_j(S)\ge w/3$. Join this chord to the two horizontal extrema. The resulting triangles have disjoint interiors, so
\[
 \tfrac12 h_j(S)(L_j(S)+R_j(S))\le|\mathcal L_j(S)|=2\pi S,
 \qquad L_j(S)+R_j(S)\le 12\pi S/w .
\]
The bodies for $\tau_1/2\le\tau\le S$ are contained in a fixed box by nesting, and their areas are at least $\pi\tau_1$. Their inradii are bounded below, since a Hausdorff limit of convex bodies in this box with these areas has nonempty interior. For each $j$ choose a disk of fixed radius independent of $j$ in $\mathcal L_j(\tau_1/2)$. By nesting, this disk lies in every slice for $\tau_1/2\le\tau\le S$. Use its center as the origin for radial graphs. Restarting at remaining time $S$, the interior estimates of Andrews \cite[Theorem~II2.5]{And98} give uniform spatial derivative bounds on $[\tau_1,\tau_2]$, since the elapsed time is at least $S-\tau_2>0$. The evolution equation gives the corresponding time derivative bounds. Passing to a subsequence on which the centers converge gives smooth convergence on this interval. A diagonal argument gives a compact convex ancient flow with area $2\pi\tau$ and positive curvature by the strong maximum principle.

\emph{Identification.} Nesting and the initial graph limits confine the ancient flow to $b\le y\le u$. By \eqref{eq:chord} its vertical width tends to $w$ as $\tau\to\infty$. Starting from any slice at remaining time $\tau_0>0$, the limiting flow becomes extinct at $\tau=0$, since its area at that slice is $2\pi\tau_0$ and the area loss rate is $2\pi$. A shrinking circle cannot stay in this strip for all backward times. The classification of Daskalopoulos, Hamilton and Sesum \cite[Theorem~1.1]{DHS10} gives an Angenent oval. The strip fixes its scale and vertical position, and the area fixes extinction at $\tau=0$. Passing to $\eta_j\to\eta$ along the subsequence, the point $(0,\eta)$ belongs to every limiting body. Their intersection is the extinction point, so the horizontal center is zero and $\eta=c$. This proves \eqref{eq:oval} for the full sequence. \end{proof}

\begin{remark}[Strip limits for a fixed angular weight]\label{rem:angular}
In Theorem~\ref{thm:stretch}, replace the CSF by the WCSF with a fixed smooth time-independent weight $a:S^1\to[1,\lambda]$. The weight now determines both the selected chord and the limiting position on it. Put
\[
 I=\int_{S^1} a\,d\theta,\qquad
 \rho=\frac1I\int_{\{\nu_1<0\}}a(\nu)\,d\theta .
\]
Choose $m$ by $|B\cap\{x\le m\}|=\rho|B|$, and define $b,u,w$ from the chord at $m$ as in the theorem. Let $\beta_a$ be the extinction height of the compact ancient solution with minimal strip $0<y<1$, unique up to translation by Bourni and Richards \cite[Theorem~1.1]{BR24}. Then
\[
 (\xi_j/D_j,\eta_j)\longrightarrow (m,b+w\beta_a).
\]
The translated flows converge as in Theorem~\ref{thm:stretch} to the corresponding ancient solution in $b<y<u$, with extinction time zero and extinction point $(0,b+w\beta_a)$.

Indeed, the area loss rate is $I$, and for $\tau\ge1$ the same slope estimates give
\[
 \left|\frac{d}{d\tau}|\mathcal L_j(\tau)\cap\{x\le0\}|-\rho I\right|
 \le 2\lambda/\tau .
\]
Integrating gives an error of at most $I+2\lambda\log T_j$ in the initial left area relative to $\rho|K_j(0)|$ for $T_j\ge1$. Since $IT_j=D_j|B_j|$, this identifies $m$. In \eqref{eq:chord} replace $4/\sqrt S$ by $4\sqrt{\lambda/S}$ and take $S>\max\{64\lambda,2\tau_2\}$. The same compactness argument with area $I\tau$ gives an ancient solution with minimal strip $b<y<u$. Proposition~\ref{prop:existence} applied from any slice gives point extinction at $\tau=0$. As in the theorem, every subsequential limit of $(0,\eta_j)$ belongs to all limiting bodies and hence is the extinction point. The strip and the horizontal extinction coordinate now fix the spatial translation, and parabolic scaling gives the stated height.

Reflection symmetry $a(-\nu_1,\nu_2)=a(\nu_1,\nu_2)$ gives $\rho=1/2$, so the selected chord bisects area. If $a$ is even, then $\rho=1/2$ and $\beta_a=1/2$. Indeed, rotation by $\pi$ about $(0,1/2)$ preserves the normalized unit strip solution by uniqueness once its horizontal extinction coordinate and extinction time are fixed at zero.
\end{remark}

\subsection{Limiting extinction depths of flat triangles}
\begin{figure}[htbp]
\centering
\includegraphics{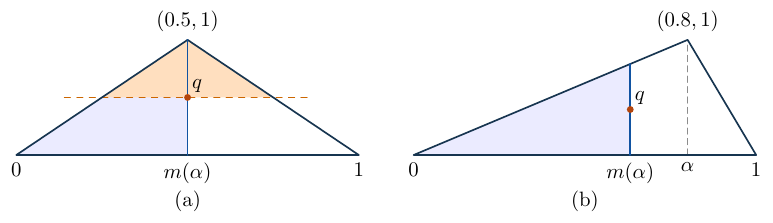}
\caption{The selected chord in compressed coordinates. In (a) the cap above the limiting point has a quarter of the total area. In (b) the altitude and the area bisector are distinct.}
\label{fig:triangles}
\end{figure}

For $0\le\alpha\le1$ write $B(\alpha)=\operatorname{conv}\{(0,0),(1,0),(\alpha,1)\}$. Its vertical area bisector $x=m(\alpha)$ and the length $w(\alpha)$ of the corresponding chord are given by
\begin{equation}\label{eq:oblique}
 m(\alpha)=\begin{cases}
 \sqrt{\alpha/2},&\alpha\ge1/2,\\
 1-\sqrt{(1-\alpha)/2},&\alpha\le1/2,
 \end{cases}
 \qquad w(\alpha)=\frac1{\sqrt{2\max\{\alpha,1-\alpha\}}}.
\end{equation}
Indeed, for $\alpha\ge1/2$ the bisector lies at or to the left of the apex and $m(\alpha)^2/(2\alpha)=1/4$. Reflection gives the other case. Thus the limit in compressed coordinates is $(m(\alpha),w(\alpha)/2)$, as illustrated in Figure~\ref{fig:triangles}.

\begin{corollary}[The limiting depth of flat triangles]\label{cor:triangle}
Under the assumptions of Theorem~\ref{thm:stretch} with $B=B(\alpha)$, set
$s=\sqrt{\max\{\alpha,1-\alpha\}/2}$. Then
\begin{equation}\label{eq:triangle-depth}
 \lim_{j\to\infty}\depth_{K_j(0)}(\Theta_j)
 =2s-s^2-\tfrac12\ \ge\ \tfrac14 ,
\end{equation}
with equality precisely for $\alpha=1/2$. In particular, there are smooth
positively curved initial bodies with extinction depth tending to $1/4$.
\end{corollary}

\begin{proof}
Depth is unchanged by compression. Cap fractions are jointly continuous
in the body, the marked point and the cutting direction by dominated
convergence, so compactness of $S^1$ gives continuity of depth. By
Theorem~\ref{thm:stretch} it suffices to compute the depth of
$q=(m(\alpha),w(\alpha)/2)$ in $B(\alpha)$.

By reflection take $\alpha\ge1/2$, so $s=m(\alpha)$ and $\alpha=2s^2$.
The barycentric coordinates of $q$ in the order of the vertices above are
\[
 a=1-\frac{s}{2}-\frac1{4s},\qquad b=\frac{s}{2},\qquad c=\frac1{4s}.
\]
We have $0<a\le b\le c\le1/2$, since $1/2\le s\le1/\sqrt2$ and
$b-a=(2s-1)^2/(4s)$.

A line minimizing cap area through $q$ has $q$ as its chord midpoint.
Indeed, if $\rho(\theta)$ is the radial function about $q$, the cap
area is $\tfrac12\int_\theta^{\theta+\pi}\rho^2$, whose derivative
vanishes precisely when the two radii agree. One side of such a chord
is a triangle. If it cuts the two edges from the apex, its intercepts
as fractions of the edge lengths are $2a,2b$, because $q$ is the
midpoint. Thus its area fraction is $4ab$. The other choices of vertex
give $4ac$ or $4bc$. All three fractions are at most $4bc=1/2$, so
their complements are at least $1/2$. The value $4ab$ is realized
by taking the indicated intercepts on the two edges. It follows that
\[
 \depth_{B(\alpha)}(q)=4ab=2s-s^2-\tfrac12 .
\]
This expression increases strictly on $[1/2,1/\sqrt2]$.

Finally, approximate $B(1/2)$ by smooth positively curved bodies of
height one in $0\le y\le1$, for instance by smoothing the support
function in angle, adding a small positive constant and normalizing
the heights. Stretch horizontally by any factors $D_j\to\infty$ and
apply \eqref{eq:triangle-depth}.
\end{proof}

\subsection{Uniform convergence in all stretching directions}\label{sec:uniform}
The winding number argument in Section~\ref{sec:affine} requires control of the entire loop of pulled-back extinction points for a single large stretch factor. Put
\[
 S(R,\theta)=I+(R-1)v(\theta)\otimes v(\theta),\qquad
 \Phi_K(R,\theta)=S(R,\theta)^{-1}\Theta(S(R,\theta)K).
\]
For each fixed smooth convex body $K$,
\begin{equation}\label{eq:uniform-stretch}
 \lim_{R\to\infty}\sup_\theta|\Phi_K(R,\theta)-q_K(\theta)|=0.
\end{equation}
By similarity equivariance we may translate and scale $K$ into the disk of radius $1/2$ about the origin. Take $R_j\to\infty$ and any sequence of directions. Passing to a subsequence, choose real representatives $\theta_j\to\theta$ and define
\[
 U_j z=(z\cdot v(\theta_j),z\cdot e(\theta_j)),\qquad
 B_j=U_jK+(0,1/2),\qquad H_j(x,y)=(R_jx,y).
\]
Then $B_j\to B=UK+(0,1/2)$, where $U=\lim_j U_j$, and all $B_j$ lie in $0\le y\le1$. Since $H_jU_j=U_j S(R_j,\theta_j)$, Theorem~\ref{thm:stretch} gives
\[
 U_j\Phi_K(R_j,\theta_j)+(0,1/2)
 =H_j^{-1}\Theta(H_jB_j)\longrightarrow Uq_K(\theta)+(0,1/2).
\]
The limit is the midpoint of the vertical area bisector of $B$. Continuity of the bisecting chord gives $q_K(\theta_j)\to q_K(\theta)$. Thus every sequence has a subsequence along which the error tends to zero, proving \eqref{eq:uniform-stretch}.

\subsection{The limit at a fixed fraction of the extinction time}\label{sec:clipping}
We now return to the second time scale, which we will use in Section~\ref{sec:finite-bisectors} to bound the stretch factors. If $T_j$ is the lifetime after stretching $B_j$ by a factor $R_j$, then $T_j=R_j|B_j|/(2\pi)$. Thus in the time variable $\sigma=t/R_j$ below, observing the flow at $t=sT_j$ amounts to taking $\sigma_j=s|B_j|/(2\pi)$ for $0\le s<1$.

\begin{lemma}[Removal of two equal-area caps]\label{lem:clip}
Let $B_j$ be smooth convex bodies converging in Hausdorff distance to a planar convex body $B$, and let $R_j\to\infty$. Put $H_j(x,y)=(R_jx,y)$. Let $K_j(t)$ be the CSF from $H_jB_j$ and set
\[
 C_j(\sigma)=H_j^{-1}K_j(R_j\sigma),\qquad
 0\le\sigma<|B_j|/(2\pi).
\]
Then $C_j(\sigma)$ converges in Hausdorff distance, uniformly on compact subintervals of $0\le\sigma<|B|/(2\pi)$, to
\[
 C(\sigma)=B\cap\{\ell(\sigma)\le x\le r(\sigma)\},
\]
where the parts of $B$ to the left and right of this strip each have area $\pi\sigma$. At $\sigma=0$ the strip is the smallest vertical strip containing $B$.
\end{lemma}

\begin{proof}
Let $\sigma_j\to\sigma<|B|/(2\pi)$. Since $C_j(\sigma_j)\subseteq B_j$, we may pass to a Hausdorff limit $C\subseteq B$. The area formula gives
$|C|=|B|-2\pi\sigma>0$.
Fix $x_0$ in the interior of the horizontal projection of $C$. In the stretched coordinates the line $x=R_jx_0$ stays at distance at least $cR_j$ from both horizontal extremes up to time $R_j\sigma_j$, by convergence at that time and nesting. The vertical heights are bounded, so convexity bounds the slopes of both graphs there by $O(R_j^{-1})$. By the turning calculation in Theorem~\ref{thm:stretch},
\[
 \frac{d}{dt}|K_j(t)\cap\{x\le R_jx_0\}|=-\pi+O(R_j^{-1}).
\]
Integration and division by $R_j$ yield
\[
 |C\cap\{x\le x_0\}|=|B\cap\{x\le x_0\}|-\pi\sigma .
\]
Letting $x_0$ tend to the two ends of the projection identifies both discarded areas. The part of $B$ between these cuts contains $C$ and has the same area, so the two convex bodies coincide. The cuts depend continuously on $\sigma$, and the argument applies to every convergent sequence $\sigma_j$. This proves the asserted uniform convergence.
\end{proof}

\section{The sharp lower bound for even weights}\label{sec:even}
The flat-triangle limit suggests that $1/4$ is the optimal lower bound. We first show that every midpoint of an area-bisecting chord of a planar convex body has depth at least $1/4$. We then prove that the convex hull of these midpoints contains the extinction point for every flow with an even weight that shrinks to a point. The proof of the lower bound is independent of the strip estimates.
\subsection{Comparison with an equal-area triangle}
\begin{lemma}\label{lem:bisector-depth}
For any planar convex body $K$ and $p\in\mathcal M(K)$, we have
$\depth_K(p)\ge 1/4$, with strict inequality if $\partial K$ is $C^1$. If $p$ is the midpoint of an area bisector, equality holds precisely when $K$ is a triangle and the bisector is a median.
\end{lemma}

\begin{proof}
First let $q$ be the midpoint of an area bisector $AB$. Fix a closed half-plane $H$ with boundary $m$ through $q$. If $m$ contains $AB$, the area fraction is $1/2$. Otherwise label the endpoints so that $B\in\operatorname{int} H$. Take a supporting line $n$ of $K$ at $A$. On $n$ choose $E,F$ with midpoint $A$ so that $\Delta=\triangle BEF$ has area $|K|$. We claim that
\begin{equation}\label{eq:cap-transfer}
               |K\cap H|\ge|\Delta\cap H|.
\end{equation}
Indeed, $AB$ bisects both areas, so we can compare the two sides of $AB$ separately. On the $E$-side (Figure~\ref{fig:quarter-cut}), let the ray of $m$ from $q$ meet $\partial K$ at $P$ and $\partial\Delta$ at $Q$.

\begin{figure}[!ht]
\centering
\includegraphics{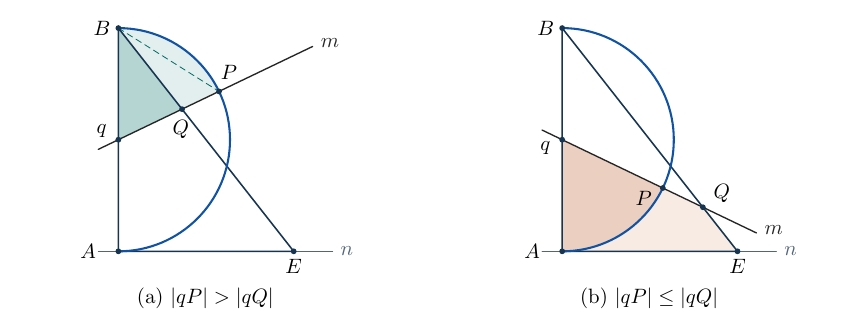}
\caption{Comparison on the $E$-side of $AB$. The blue arc belongs to $\partial K$. In (a) compare the portions in $H$ directly. In (b) compare the complementary portions and subtract from the common area $|K|/2$. The darker region is contained in the lighter one in each panel.}
\label{fig:quarter-cut}
\end{figure}

If $|qP|>|qQ|$, then $Q$ lies in the interior of $BE$, since the ray cannot pass through the base and remain in the supporting half-plane bounded by $n$. Thus
\[
 \triangle BAE\cap H=\triangle BqQ\subsetneq\triangle BqP\subset K\cap H .
\]
If $|qP|\le |qQ|$, take any point $z$ of $K$ on this side outside $H$. The segment $Bz$ meets $m$ in $[q,P]\subseteq[q,Q]$. Thus $z$ lies in the closed angle $ABE$. As $z$ also lies in the closed half-plane bounded by $n$ that contains $B$, we have $z\in\triangle BAE$. The desired comparison now follows by subtraction. Repeating the argument on the $F$-side proves \eqref{eq:cap-transfer}.

Let $U,V$ be the midpoints of $BE,BF$. The parallelogram $BUAV$ is centered at $q$ and has half the area of $\Delta$. Since $m$ bisects the parallelogram, $|\Delta\cap H|\ge|\Delta|/4$.

Equality throughout forces $U,V\in m$, since otherwise one of them lies in the interior of $H$ and $H$ contains positive area of $\Delta$ outside the parallelogram. In particular $m\parallel n$. The first case above is strict, so the two closed caps opposite $B$ coincide by inclusion and equality of area. Thus $E,F\in K$, whence $\Delta\subseteq K$ and $K=\Delta$. Conversely, for $\Delta$ the line $UV$ cuts off the triangle $BUV$ of area $|\Delta|/4$.

Finally, if $p$ is a convex combination of such midpoints, any closed half-plane through $p$ contains at least one of them and hence a parallel cap through that midpoint. Applying the midpoint bound in a minimizing direction proves both assertions about $\mathcal M(K)$.
\end{proof}

\subsection{Rotation of an area bisector}
For a fixed smooth $K$, write $e=e(\theta)$ and $v=e'(\theta)$. Denote the bisecting line parallel to $e$ by $L(\theta)=\{z:z\cdot v=h(\theta)\}$, and let its chord have midpoint $q(\theta)$ and endpoints $P_\pm=q\pm\ell e$. Here $\ell>0$ is the half-length. The chord is transverse to the boundary, and the area of the cap $z\cdot v\ge h$ has derivative $-2\ell$ with respect to $h$. Thus these quantities depend smoothly on $\theta$ and, for a smooth flow, on time.

\begin{lemma}\label{lem:swept-area}
We have $q_\theta\parallel e$. Unless $q$ is constant, every $L(\theta)$ has midpoints of area bisectors strictly on both sides. In particular, for every fixed unit vector $u$,
\[
             u\cdot q(\theta)=\max_\varphi u\cdot q(\varphi)
             \quad\Longrightarrow\quad q_\theta(\theta)=0 .
\]
\end{lemma}
\begin{proof}
As $L(\theta)$ rotates, its normal velocity at $q+se$ is $q_\theta\cdot v+s$. The net swept area vanishes, so integration over $-\ell\le s\le\ell$ gives $q_\theta\cdot v=0$. In particular,
\[
                h_\theta=(q\cdot v)_\theta=-q\cdot e .
\]
Fix an initial direction and write it as $\theta=0$. Put
$Y(\theta)=(q(\theta)-q(0))\cdot v(0)$ and $q_\theta=\gamma e$.
Then $Y'=\gamma\sin\theta$, so $Y'$ vanishes at both endpoints. Since $Y(0)=Y(\pi)=0$ by periodicity, $Y$ vanishes to at least second order there. Integration by parts yields
\begin{equation}\label{eq:balance-midpoint}
 \int_0^\pi\frac{Y(\theta)}{\sin^2\theta}\,d\theta
 =[-Y(\theta)\cot\theta]_0^\pi+\int_0^\pi\gamma(\theta)\cos\theta\,d\theta
 =(q(\pi)-q(0))\cdot e(0)=0.
\end{equation}
If all midpoints lie on one closed side of $L(0)$, then $Y$ has one sign. Thus $Y\equiv0$, and $Y'=\gamma\sin\theta$ gives $\gamma\equiv0$.

At a maximum of $u\cdot q$, a nonzero $q_\theta$ would be parallel to the bisecting line and perpendicular to $u$. This would put all midpoints on one closed side of that line, a contradiction.
\end{proof}

\subsection{Evolution at a supporting midpoint}
\begin{proof}[Proof of Theorem~\ref{thm:even-quarter}]
Fix $t<T$ and a unit vector $u$. At any angle maximizing $u\cdot q(\theta,t)$, Lemma~\ref{lem:swept-area} gives $q_\theta=0$. Writing $q_\theta=\gamma e$, we obtain at this angle
\[
 q_{\theta\theta}=\gamma_\theta e,\qquad
 P_{\pm,\theta}=\pm(\ell_\theta e+\ell v),\qquad
 |P_{\pm,\theta}|^2=\ell_\theta^2+\ell^2>0 .
\]
The endpoint tangents are parallel, so the outward normals are opposite. Along either arc between the endpoints the normal turns through $\pi$. Denote the arc in $\{z\cdot v\ge h\}$ by $\Gamma$. Since the weight is even,
\[
 \int_{\Gamma}a(\nu,t)\kappa\,ds
   =\frac12\int_{\partial K(t)}a(\nu,t)\kappa\,ds .
\]
Indeed, on each arc of positive curvature the normal angle is a smooth coordinate and $a$ is the ratio of inward speed to curvature. By convexity the normal angle is nondecreasing along the positively oriented curve, so the angular images of the components of $\{\kappa>0\}$ have disjoint interiors modulo $2\pi$. Their lengths sum to $\int_{\partial K(t)}\kappa\,ds=2\pi$. The omitted angles thus form a null set, and points of zero curvature contribute no area loss. The two arcs correspond to opposite semicircles, on which the angular integrals agree by evenness.

Differentiating $|K(t)\cap\{z\cdot v\ge h(\theta,t)\}|=|K(t)|/2$ at fixed $\theta$ gives
\[
 -\int_\Gamma a(\nu,t)\kappa\,ds-2\ell h_t
   =-\frac12\int_{\partial K(t)}a(\nu,t)\kappa\,ds .
\]
The integrals cancel, so $q_t\cdot v=h_t=0$.

Let $N$ be the outward normal at $P_+$. For either endpoint, projection onto $N$ removes the tangential terms in both the velocity and the second derivative. Since $a(-N,t)=a(N,t)$, the flow equation in the local parameter $\theta$ gives
\[
 P_{\pm,t}\cdot N=\frac{a(N,t)}{\ell_\theta^2+\ell^2}P_{\pm,\theta\theta}\cdot N .
\]
Average the two identities. Both $q_t$ and $q_{\theta\theta}$ are parallel to $e$, and $N\cdot e\ne0$ by transversality. Consequently, at every maximizing angle,
\begin{equation}\label{eq:quarter-extreme}
 q_t=\frac{a(N,t)}{\ell^2+\ell_\theta^2}\,q_{\theta\theta},
 \qquad u\cdot q_t\le0 .
\end{equation}
The upper right derivative of $\max_\theta u\cdot q(\theta,t)$ is therefore nonpositive. Indeed, take maximizers at $t+\delta$ and compare at the same angles at time $t$. Every limit angle as $\delta\downarrow0$ maximizes at $t$. The maximum is locally Lipschitz, so it is nonincreasing. This maximum is the support function of $\mathcal M(K(t))$ in direction $u$, proving the inclusion.

Since $\mathcal M(K(t))$ is compact and contained in $K(t)$, point extinction and nesting give $\Theta\in\mathcal M(K(t))$ for every $t<T$. Lemma~\ref{lem:bisector-depth} gives the strict lower bound. Together with Corollary~\ref{cor:triangle}, it gives sharpness even for the CSF.
\end{proof}

\begin{corollary}[Distance to a supporting line]\label{cor:width-quarter}
Let $H$ be a supporting line of a planar convex body $K$, and let $w$ be the width of $K$ perpendicular to $H$. Then
\[
 \operatorname{dist}(p,H)\ge\tfrac14 w
 \qquad\text{for every }p\in\mathcal M(K),
\]
with strict inequality if $\partial K$ is $C^1$. In particular, the strict bound holds for the extinction point in Theorem~\ref{thm:even-quarter} at every earlier time. The constant is sharp even for the CSF.
\end{corollary}

\begin{proof}
Normalize the two supporting lines to $y=0$ and $y=1$, with $H=\{y=0\}$. Since height is affine, it suffices to consider the midpoint $q$ of an area-bisecting chord $AB$. Let $u_1,u_2$ be the heights of $A,B$. If either is one, the claim is immediate.

From a highest point $Z$ extend the rays $ZA,ZB$ to points $A',B'$ on $H$ (Figure~\ref{fig:support}). Every segment from $Z$ to the half of $K$ across $AB$ meets $[A,B]$. This half and $\triangle ZAB$ therefore lie in $\triangle ZA'B'$ and have disjoint interiors. Consequently
\[
 |\triangle ZA'B'|\ge \tfrac12|K|+|\triangle ZAB|
                      \ge 2|\triangle ZAB|.
\]

\begin{figure}[!htbp]
\centering
\includegraphics[width=.87\linewidth]{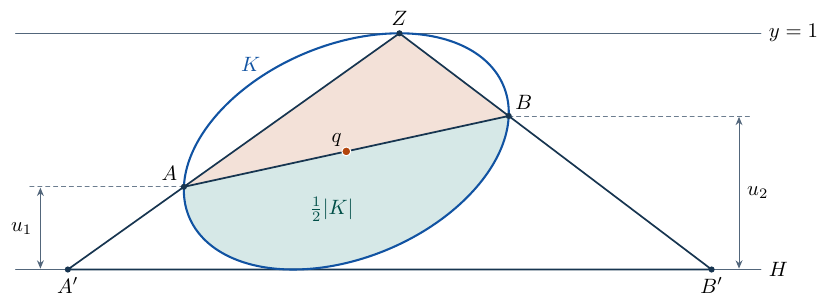}
\caption{The two shaded regions in $\triangle ZA'B'$ have disjoint interiors. The midpoint $q$ lies at height $(u_1+u_2)/2$ above $H$.}
\label{fig:support}
\end{figure}
The last inequality is strict for $C^1$ boundaries, since equality would make the cap containing $Z$ a triangle with a corner at $Z$. Comparing the side lengths along the two rays from $Z$, we get
\[
 1-u_1-u_2\le (1-u_1)(1-u_2)
 =\frac{|\triangle ZAB|}{|\triangle ZA'B'|}\le\tfrac12 .
\]
This gives $(u_1+u_2)/2\ge1/4$, with the asserted strictness.

For sharpness take the approximations to $B(1/2)$ in Corollary~\ref{cor:triangle}. In compressed coordinates the range of $2x-y$ tends to $[0,2]$, and its value at the pulled-back extinction point tends to $1/2$. Measured from the supporting line where $2x-y$ is minimal, the distance divided by the width thus tends to $1/4$. Stretching the body and its supporting lines together preserves this ratio.
\end{proof}
\FloatBarrier
\section{The affine and even-weight extinction sets}\label{sec:affine}

Section~\ref{sec:even} places the extinction point in $\mathcal M(K)$. Taking the convex hull of $Q(K)$ can fill in its indentations. By \eqref{eq:uniform-stretch}, the loops of extinction points obtained by large stretches follow $Q(K)$ even along these indentations. This suggests that the convex hull may be too large and leads us back to $\Omega(K)$.

We use the number of area bisectors through a point in two ways.
It determines the winding number of the midpoint curve, which gives
Theorem~\ref{thm:realization}. Along the flow it counts pairs of zeros
of a signed area difference. The evolution of these zeros gives
Theorem~\ref{thm:nesting}. In Section~\ref{sec:finite-bisectors} we combine these two arguments with the limit in Lemma~\ref{lem:clip} to treat points on the envelope itself.

\subsection{Winding, bisector counts and an interior criterion}

For $p\in\R^2$ let $N_K(p)$ be the number of unoriented area bisectors through $p$, possibly infinite. Write $q=q_K$, $h=q\cdot v$ and
\[
 g(\theta;p)=(q(\theta)-p)\cdot v(\theta).
\]
Thus $g$ is the signed distance from $p$ to $L(\theta)$ measured in the direction $v(\theta)$. We traverse $q$ once with $\theta$ increasing modulo $\pi$. The index formula below is due to Fechtor-Pradines \cite[Theorem~4]{FP15}. We also characterize the exterior and interior of $\Omega(K)$, including interior points on the envelope.

\begin{lemma}\label{lem:affine-index}
For $p\notin Q(K)$ the integer $N_K(p)$ is finite and odd, and
\begin{equation}\label{eq:affine-index}
 \operatorname{ind}(q,p)=\frac{1-N_K(p)}{2}.
\end{equation}
The unbounded component of $\R^2\setminus Q(K)$ consists precisely of the points $p\notin Q(K)$ with $N_K(p)=1$.

For every $p\in\R^2$, including $p\in Q(K)$, we have
\begin{equation}\label{eq:interior-signs}
 p\in\operatorname{int}\Omega(K)
 \quad\Longleftrightarrow\quad
 \begin{gathered}
 g(\cdot;p)\text{ takes strictly alternating signs}\\
 \text{at four cyclically ordered angles on }S^1.
 \end{gathered}
\end{equation}
\end{lemma}

\begin{proof}
\emph{The index and the exterior.}
Fix $p$ and abbreviate $g(\theta;p)$ to $g(\theta)$. Since $q_\theta\cdot v=0$ by Lemma~\ref{lem:swept-area},
\[
 q-p=-g'e+gv,\qquad g(\theta+\pi)=-g(\theta).
\]
In particular, $p\in Q(K)$ exactly when $g$ has a multiple zero. Suppose first that $p\notin Q(K)$. All zeros are simple and hence finite in number by compactness. There are $N_K(p)$ zeros
modulo $\pi$, an odd number by the sign reversal. In complex notation
$q-p=e^{i\theta}(-g'+ig)$. Over $2\pi$ the second factor crosses the
positive real axis exactly $N_K(p)$ times, always downwards. The first
factor contributes one turn, and $q$ traverses its parameter circle
twice. This proves \eqref{eq:affine-index}.

The index vanishes on the unbounded component. Conversely, suppose $p\notin Q(K)$ and
there is just one bisector $L(\theta_0)$ through $p$. Its intersections
with the other bisectors extend continuously to the omitted direction
by assigning the midpoint of $K\cap L(\theta_0)$ there. Indeed, differentiating
the equation of the moving line gives the two equations
$z\cdot v=h$ and $z\cdot e=-h'$ for the limiting intersection.
The resulting image is a compact interval on $L(\theta_0)$ missing $p$.
The ray from $p$ away from this interval avoids $Q(K)$, since a
midpoint on $L(\theta_0)$ belongs to that interval.

\emph{The interior.}
Now let $p$ be arbitrary. Four strictly alternating signs at $p$ persist for all points near $p$. Each such point lies on at least two distinct bisectors and hence belongs to $\Omega(K)$ by the exterior criterion.

Conversely, suppose there are no four such signs. There is a half-turn $[\alpha,\alpha+\pi]$ on which $g\ge0$ with zero endpoint values. Indeed, if $g\not\equiv0$, start at a positive value and move through a half-turn to its negative. No negative value can precede a later positive value on this interval. Taking $\alpha+\pi$ to be the supremum of the angles with positive values on this half-turn gives the claim by antiperiodicity. If $g\equiv0$, any $\alpha$ works.

For $\varepsilon>0$ put $p_\varepsilon=p+\varepsilon e(\alpha)$. Then
\[
 g(\theta;p_\varepsilon)=g(\theta;p)+\varepsilon\sin(\theta-\alpha)
\]
is positive on $(\alpha,\alpha+\pi)$ and has simple zeros at the endpoints, since $g'(\alpha)\ge0$ and $g'(\alpha+\pi)\le0$. Hence $p_\varepsilon\notin Q(K)$ and $N_K(p_\varepsilon)=1$. Thus $p_\varepsilon\notin\Omega(K)$, proving \eqref{eq:interior-signs} as $\varepsilon\downarrow0$.
\end{proof}

\subsection{Realizing points by finite stretches}\label{sec:finite-stretches}

\begin{proof}[Proof of Theorem~\ref{thm:realization}]
Recall the map $\Phi_K(R,\theta)=S(R,\theta)^{-1}\Theta(S(R,\theta)K)$ from Section~\ref{sec:uniform}, where $R\ge1$ and $\theta\in\R/\pi\mathbb Z$.
By polar decomposition and the similarity equivariance of the CSF,
the image of $\Phi_K$ is $\mathcal E(K)$. To see continuity, let smooth convex bodies $B_j$ converge in Hausdorff distance to a smooth convex body $B$. For each $\delta>0$, the dilation of $B$ by $1+\delta$ about its interior point $\Theta(B)$ eventually contains $B_j$. Comparison puts $\Theta(B_j)$ in the dilated flow at time $|B_j|/(2\pi)\to |B|/(2\pi)$. Letting $j\to\infty$ and then $\delta\downarrow0$ gives $\Theta(B_j)\to\Theta(B)$ and hence continuity of $\Phi_K$.

By \eqref{eq:uniform-stretch}, $\Phi_K(R,\cdot)$ converges uniformly to
$q_K$. Hence $Q(K)\subseteq\overline{\mathcal E(K)}$.
Now fix $p\in\operatorname{int}\Omega(K)\setminus Q(K)$. It lies in a
bounded component of $\R^2\setminus Q(K)$, so
Lemma~\ref{lem:affine-index} gives $\operatorname{ind}(q_K,p)\ne0$.
Choose $R_0$ so large that
\[
 \sup_\theta|\Phi_K(R_0,\theta)-q_K(\theta)|
 <\operatorname{dist}(p,Q(K)).
\]
The straight-line homotopy between these two loops avoids $p$, so
$\Phi_K(R_0,\cdot)$ also has nonzero index about $p$. Decreasing $R$ from
$R_0$ to $1$ contracts the loop to $\Theta(K)$. The contraction must pass
through $p$, as claimed.
\end{proof}

\subsection{Strict nesting under even weights}
We now fix $p$ and follow the bisectors through $p$ as the body evolves.
Write $\Omega(t)=\Omega(K(t))$. For $p\in\operatorname{int}K(t)$ let
$r(\theta,t)$ be the radial function of $K(t)$ about $p$ and set
\[
 u=\tfrac12 r^2,\qquad
 D(\theta,t;p)=\int_\theta^{\theta+\pi}u(\phi,t)\,d\phi
                      -\tfrac12|K(t)|.
\]

\begin{lemma}[The area difference]\label{lem:area-difference}
Let $K(t)$ evolve with a smooth positive even weight.
Fix $0\le t_1<t_2<T$ and $p\in\operatorname{int}K(t_2)$.
For $t\in[t_1,t_2]$,
\begin{equation}\label{eq:exterior-zeros}
 p\notin\Omega(t) \quad\Longleftrightarrow\quad
 D(\cdot,t;p)\text{ has exactly two zeros on }S^1\text{, both simple.}
\end{equation}
The sign of $D(\theta,t;p)$ agrees with that of $g(\theta;p)$ for $K(t)$. Moreover, for fixed $p$ the area difference satisfies a uniformly
parabolic equation with smooth coefficients,
\begin{equation}\label{eq:area-difference-flow}
 D_t=\alpha D_{\theta\theta}+\beta D_\theta,\qquad
 \alpha(\theta,t)\ge c>0\quad\text{on }S^1\times[t_1,t_2].
\end{equation}
\end{lemma}

\begin{proof}
\emph{The exterior criterion.}
The area cut off by $\{z:z\cdot v(\theta)\ge b\}$ decreases strictly as $b$ increases between the two support values. It gives the cap area in the definition of $D$ at $b=p\cdot v(\theta)$ and half the total area at $b=q_{K(t)}(\theta)\cdot v(\theta)$. This proves the sign agreement.

Suppress the fixed parameter $p$ and write $\widetilde f(\theta,t)=f(\theta+\pi,t)$. Then $\widetilde D=-D$ and $D_\theta=\widetilde u-u$.
The zeros of $D$ correspond in antipodal pairs to the area bisectors
through $p$. A zero is multiple precisely when the two radii agree,
i.e., when $p$ is the chord midpoint. Thus all zeros are simple exactly
when $p\notin Q(K(t))$. In that case Lemma~\ref{lem:affine-index}
identifies the exterior by the existence of exactly one bisector through
$p$. This proves \eqref{eq:exterior-zeros}.

\emph{Uniform parabolicity.}
The radial function is smooth in $\theta,t$ and the center, even at
zero curvature. Indeed, if $\delta=\operatorname{dist}(p,\partial K(t_2))$,
nesting gives $(P-p')\cdot\nu(P)\ge\delta/2$ for $P\in\partial K(t)$ and
$|p'-p|<\delta/2$, so all radial intersections are transverse.

Fix $\theta$ and let $\Sigma(\theta,t)$ be the arc with polar angles in $[\theta,\theta+\pi]$.
The outward normal at $p+r e(\theta)$ is parallel to
$r e(\theta)-r_\theta e'(\theta)$, so its angle is
\[
 \psi(\theta,t)=\theta-\arctan\frac{r_\theta}{r}
               =\theta-\arctan\frac{u_\theta}{2u}.
\]
Put $A(\phi,t)=a(e(\phi),t)$, which is $\pi$-periodic by evenness.
The cutting line is fixed, so only $\Sigma(\theta,t)$ contributes to
the area change in the half-plane. Using $d\phi=\kappa\,ds$ along the
arc from normal angle $\psi$ to $\widetilde\psi$, we obtain
\begin{align*}
 D_t
 &= -\int_{\Sigma(\theta,t)} a(\nu,t)\kappa\,ds
    +\frac12\int_{\partial K(t)}a(\nu,t)\kappa\,ds\\
 &= -\int_{\psi}^{\widetilde\psi} A(\phi,t)\,d\phi
    +\int_\theta^{\theta+\pi} A(\phi,t)\,d\phi\\
 &= \int_{\widetilde\psi}^{\theta+\pi} A(\phi,t)\,d\phi
    -\int_\psi^\theta A(\phi,t)\,d\phi .
\end{align*}
Here we used $\tfrac12\int_0^{2\pi}A(\phi,t)\,d\phi
=\int_\theta^{\theta+\pi}A(\phi,t)\,d\phi$ in the second line.
For $\rho>0$ and $\sigma\in\R$ define
\[
 G(\theta,\rho,\sigma,t)=
 \int_{\theta-\arctan(\sigma/(2\rho))}^{\theta} A(\phi,t)\,d\phi .
\]
Shifting the limits $\widetilde\psi$ and $\theta+\pi$ by $-\pi$ and
using the periodicity of $A$ again gives
\[
 D_t=G(\theta,\widetilde u,\widetilde u_\theta,t)
      -G(\theta,u,u_\theta,t).
\]
For $0\le s\le1$ set $(U(s),V(s))=(1-s)(u,u_\theta)+s(\widetilde u,\widetilde u_\theta)$.
Since $(U',V')=(D_\theta,D_{\theta\theta})$,
\[
 D_t=\int_0^1\frac{d}{ds}G(\theta,U(s),V(s),t)\,ds
    =\alpha D_{\theta\theta}+\beta D_\theta,
\]
where
\[
 \alpha(\theta,t)=\int_0^1G_\sigma(\theta,U(s),V(s),t)\,ds,\qquad
 \beta(\theta,t)=\int_0^1G_\rho(\theta,U(s),V(s),t)\,ds.
\]
Both coefficients are smooth and $\pi$-periodic, as a half-turn
reverses the segment and leaves $G$ unchanged. Since $U(s)>0$ and
\[
 G_\sigma(\theta,\rho,\sigma,t)=\frac{2\rho}{4\rho^2+\sigma^2}
 A\bigl(\theta-\arctan(\sigma/(2\rho)),t\bigr)>0,
\]
compactness gives the uniform lower bound in \eqref{eq:area-difference-flow}.
\end{proof}

We will use the following local form of the zero-count argument both here and in Section~\ref{sec:finite-bisectors}. It allows the initial zeros to be degenerate.

\begin{lemma}[Zeros on an interval]\label{lem:local-zeros}
Let $D$ be a smooth solution of \eqref{eq:area-difference-flow} on $[\theta_0,\theta_1]\times[t_1,t_2]$ with smooth coefficients and $\alpha>0$. Suppose the endpoint values never vanish.
\begin{enumerate}
\item If $D(\cdot,t_1)$ has one weak sign, then $D(\cdot,t)$ has no zeros for $t_1<t\le t_2$.
\item If the endpoint signs are opposite and $D(\cdot,t_1)$ changes sign just once, then $D(\cdot,t)$ has exactly one zero for $t_1<t\le t_2$, and it is simple.
\end{enumerate}
In the second case, after changing the overall sign if necessary, the initial data are nonnegative to the left of some point and nonpositive to its right.
\end{lemma}
\begin{proof}
The first assertion follows from the strong maximum principle.
For the second, count sign changes using ordered points with strictly
alternating signs, ignoring zeros. The endpoint signs are fixed, so
the parabolic boundary up to any later time has exactly one sign change.
By Sturm's sign-change theorem \cite[Theorem~2.1(ii)]{GH05}, each later
slice has at most one sign change, and the opposite endpoint signs
force exactly one.

By Angenent's zero-number theorem \cite[Theorem~A]{Ang91b}, the number
of distinct zeros is finite and nonincreasing for $t>t_1$ and drops
at every multiple zero. To include $t_2$, we may extend the coefficients
and Dirichlet data smoothly a little past $t_2$ and solve forward from
$D(\cdot,t_2)$, preserving the endpoint signs.
Given $t_1<t\le t_2$, choose $s\in(t_1,t)$ at which all zeros are simple.
Such a time exists since only finitely many drops can occur on
$[(t_1+t)/2,t]$. At time $s$ each zero changes sign, so there is
exactly one zero. The opposite endpoint signs preclude any further
drop. Thus the unique zero at time $t$ is simple.
\end{proof}

\begin{proof}[Proof of Theorem~\ref{thm:nesting}]
\emph{Strict nesting.}
A center of symmetry persists by uniqueness and evenness of the weight.
In this case all bisecting chords have that center as their midpoint.
Assume now that $K(t_1)$ is not centrally symmetric. Since
$\Omega(t_2)\subseteq\mathcal M(K(t_2))\subset\operatorname{int}K(t_2)$
by Lemma~\ref{lem:bisector-depth}, it suffices to show that
any $p\in\operatorname{int}K(t_2)$ outside $\operatorname{int}\Omega(t_1)$
lies outside $\Omega(t_2)$.

Write $D(\theta,t)=D(\theta,t;p)$. Since $K(t_1)$ is not centrally symmetric, $D(\cdot,t_1)\not\equiv0$ by $D_\theta=\widetilde u-u$. As $p\notin\operatorname{int}\Omega(t_1)$, the sign agreement in Lemma~\ref{lem:area-difference} and \eqref{eq:interior-signs} exclude four cyclically alternating strict signs of $D(\cdot,t_1)$.

Choose $\theta_0$ with $D(\theta_0,t_1)>0$ and put $\theta_1=\theta_0+\pi$. On $[\theta_0,\theta_1]$ the initial signs are ordered from positive to negative, allowing zeros. Indeed, an intervening negative value followed by a positive one would give four alternating signs. The endpoint signs persist for a short time. Lemma~\ref{lem:local-zeros} gives exactly one simple zero on this interval for all sufficiently small $t-t_1>0$. Antiperiodicity gives exactly two simple zeros on the circle.

By Angenent's periodic zero-number theorem \cite[Theorem~A and the end of Section~2]{Ang91b}, a nontrivial solution has finitely many zeros at positive times, and the number drops at a multiple zero. A nonzero antiperiodic function has at least two zeros, so both zeros remain simple through $t_2$. Here we may continue slightly past $t_2$ since $p$ is interior. By \eqref{eq:exterior-zeros}, $p\notin\Omega(t_2)$, as required.

\emph{Extinction points.}
Take $\Theta\in\mathcal E_{\mathrm{ev}}(K)$ and a corresponding flow.
The nonempty compact sets $\Omega(t)\subset K(t)$ are nested by the
first part of the proof. Since $K(t)$ shrinks to $\Theta$, their intersection
is $\{\Theta\}$. If $K$ is not centrally symmetric, then for any $0<t<T$,
\[
 \Theta\in\Omega(t)\subseteq\operatorname{int}\Omega(0).
\]
If $K$ is centrally symmetric, only its center can occur, and the CSF
attains it.

\emph{Affine pullbacks.}
Fix $A\in GL(2,\R)$ and pull the CSF from $AK$ back by $A^{-1}$.
Let $T_0$ be a unit tangent to the pulled-back curve, $\nu$ its outer normal,
$V$ its inward normal speed and $\kappa$ its curvature. Under $A$, the
inward speed and curvature become
\[
 V_A=\frac{|\det A|}{|AT_0|}\,V,\qquad
 \kappa_A=\frac{|\det A|}{|AT_0|^3}\,\kappa .
\]
Indeed, the new normal is $A^{-T}\nu/|A^{-T}\nu|$, with
$|A^{-T}\nu|=|AT_0|/|\det A|$, and the curvature formula follows by
taking the determinant of the first two derivatives. Thus $V_A=\kappa_A$
gives $V=|AT_0|^{-2}\kappa$. This weight is a smooth positive even function of the normal, so
$\mathcal E(K)\subseteq\mathcal E_{\mathrm{ev}}(K)$.
\end{proof}

\begin{proof}[Proof of Corollary~\ref{cor:closure}]
The inclusions follow directly from Theorems~\ref{thm:realization} and~\ref{thm:nesting}.
The set $\Omega(K)\setminus Q(K)$ is open, so it equals
$\operatorname{int}\Omega(K)\setminus Q(K)$. Since $\Omega(K)$ is
closed, Theorems~\ref{thm:realization} and~\ref{thm:nesting} give
\[
 \Omega(K)\subseteq\overline{\mathcal E(K)}
 \subseteq\overline{\mathcal E_{\mathrm{ev}}(K)}\subseteq\Omega(K).
\]
Taking closed convex hulls now gives the convex hull identity, since
$Q(K)\subseteq\Omega(K)\subseteq\mathcal M(K)=\operatorname{conv}Q(K)$.
\end{proof}

\subsection{Realization at points with finitely many bisectors}\label{sec:finite-bisectors}
We translate the target point to the origin and measure angles clockwise from the upward vertical. For a convex body $B$ with $0\in\operatorname{int}B$, put
\[
 w(\varphi)=(\sin\varphi,\cos\varphi),\qquad
 F_B(\varphi)=|B\cap\{x\cos\varphi\le y\sin\varphi\}|-\tfrac12|B|.
\]
Here $F_B(\varphi+\pi)=-F_B(\varphi)$, and we count its zeros modulo $\pi$. Along a flow,
$F_{K(t)}(\varphi)=D(\pi/2-\varphi,t;0)$.
Write $r_\pm^B(\varphi)$ for the radial lengths of $B$ in the directions $\pm w(\varphi)$. Polar integration gives
\begin{equation}\label{eq:radial-difference}
 2F_B'(\varphi)=(r_+^B(\varphi))^2-(r_-^B(\varphi))^2
\end{equation}
even for nonsmooth $B$. Hence $F_B$ varies continuously in $C^1$ under Hausdorff convergence as long as the origin is interior to the limit, since the radial functions then converge uniformly.

We use the two equal-area cuts of Lemma~\ref{lem:clip} to control the area difference away from the vertical. The key is that after the cuts any zero in the open half-turn must lie on a single interval where the derivative is positive.

\begin{samepage}
\begin{lemma}[The area difference after two equal-area cuts]\label{lem:cut-profile}
Let $0\in\operatorname{int}B$ and suppose the line $x=0$ is isolated among the area bisectors of $B$ through $0$. Remove two caps of equal area to obtain
\[
 C=B\cap\{-a\le x\le b\},\qquad 0<a\le b.
\]
For sufficiently small $a,b$, there exist $0<\alpha<\pi/2<\beta<\pi$ such that
\begin{enumerate}
\item $F_C$ has a constant nonzero sign on each of $(0,\alpha]$ and $[\beta,\pi)$.
\item If $a<b$, then $F_C'>0$ on $(\alpha,\beta)$. If $a=b$, then $F_C$ is a nonzero constant on $[\alpha,\beta]$.
\end{enumerate}
Moreover, $F_C=F_B$ near $0$ and $\pi$.
\end{lemma}
\end{samepage}

\begin{proof}
Near the vertical the two discarded caps lie on opposite sides of the line, so their equal areas cancel. For $0<\varphi<\pi$ the cuts shorten the radii according to
\begin{equation}\label{eq:cut-radii}
 r_+^C=\min\{r_+^B,b/\sin\varphi\},\qquad
 r_-^C=\min\{r_-^B,a/\sin\varphi\}.
\end{equation}
Consider the directions in which each ray reaches horizontal distance $a$ before leaving $B$,
\[
 J_\pm=\{\varphi\in(0,\pi):r_\pm^B(\varphi)\sin\varphi>a\}
      =\{\varphi\in(0,\pi):\pm(a,a\cot\varphi)\in\operatorname{int}B\}.
\]
By convexity these are intervals. For small $a$ both contain $\pi/2$, and their endpoints tend to $0$ and $\pi$ as $a\downarrow0$, since $B$ contains a disk about $0$.

\emph{The middle interval.}
If $a<b$, take $(\alpha,\beta)=J_+$ (Figure~\ref{fig:cut-profile}). There
$r_+^C>a/\sin\varphi\ge r_-^C$, so $F_C'>0$ by \eqref{eq:radial-difference}.
If $a=b$, take $(\alpha,\beta)=J_+\cap J_-$. Both radii then equal $a/\sin\varphi$ and $F_C$ is constant.

\begin{figure}[!htb]
\centering
\includegraphics[width=.99\linewidth]{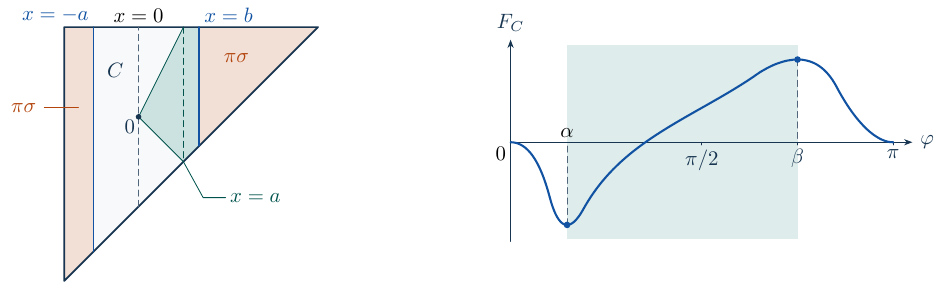}
\caption{Equal-area cuts with $a<b$. The shaded sector in $C$ consists of the rays that cross $x=a$ before leaving $C$. Their angles form the shaded interval $(\alpha,\beta)$ on the graph of $F_C$ for the same body.}
\label{fig:cut-profile}
\end{figure}

\emph{The two end intervals.}
Since the vertical bisector is isolated, $F_B$ has a fixed strict sign on each end interval for small $a$. Traverse either interval from the vertical towards the middle. Up to the first contact with a cut, $F_C=F_B$. For the rest of this interval at most one ray is shortened, and it is always the same ray. Indeed, the intervals $J_\pm$ both contain $\pi/2$, and when $a<b$ the positive ray cannot reach the cut at $x=b$ outside $J_+$.

The shortened radius equals $a/\sin\varphi$ and is still at least as long as the other one. Thus throughout this part either
\[
 F_B'\le F_C'\le0 \qquad\text{or}\qquad 0\le F_C'\le F_B'.
\]
Integrating from the first contact angle $\varphi_0$ shows that $F_C(\varphi)$ lies between $F_B(\varphi_0)$ and $F_B(\varphi)$. This proves the strict sign on both end intervals. By continuity the constant in the equal-width case is also nonzero.
\end{proof}

\begin{proof}[Proof of Theorem~\ref{thm:finite}]
\emph{A short initial flow.}
Suppose $0\in\operatorname{int}\Omega(K)$ and $N_K(0)<\infty$. Since $\Omega(K)\subseteq K$, the origin lies in $\operatorname{int}K$. By \eqref{eq:interior-signs} and the sign agreement in Lemma~\ref{lem:area-difference}, $F_K$ takes four strictly alternating signs in a full turn. Its zeros are isolated and the number of sign changes modulo $\pi$ is odd by antiperiodicity. Thus there are at least three sign changes modulo $\pi$.

Let $K(t)$ be the CSF from $K$. Surround the zeros of $F_K$ by disjoint small intervals with nonzero endpoint values. For all sufficiently small $t>0$ the signs on the complement persist. Lemmas~\ref{lem:area-difference} and~\ref{lem:local-zeros} apply since the change of angle preserves uniform parabolicity. Each interval contributes one simple zero if the initial sign changes there and none otherwise. Thus $0\notin Q(K(t))$ and at least three bisectors pass through $0$. Lemma~\ref{lem:affine-index} and Theorem~\ref{thm:realization} give
\[
 0\in\operatorname{int}\Omega(K(t))\setminus Q(K(t))
   \subseteq\mathcal E(K(t)).
\]

\emph{Bounding the stretch factors.}
Choose $t_j\downarrow0$ and realize $0$ for $K(t_j)$ by a stretch of factor $R_j\ge1$ as in Section~\ref{sec:finite-stretches}. If the factors have a bounded subsequence, take a further subsequence on which both factors and directions converge. Continuity of the extinction point, proved in Section~\ref{sec:finite-stretches}, then gives $0\in\mathcal E(K)$. Otherwise $R_j\to\infty$. Use orthogonal frames $O_j$ in which the stretches are horizontal, and pass to a subsequence with $O_j\to O$. Then
\[
 B_j=O_jK(t_j)\to B=OK,\qquad H_j(x,y)=(R_jx,y),
 \qquad \Theta(H_jB_j)=0.
\]
Applying Theorem~\ref{thm:stretch} in a common horizontal strip (after a fixed rescaling and vertical translation) shows that $x=0$ bisects $B$ and its chord has midpoint $0$. This bisector is isolated by the finiteness assumption.

Use $C_j(\sigma),C(\sigma)$ from Lemma~\ref{lem:clip}. As $\sigma\uparrow |B|/(2\pi)$ the two cuts approach $x=0$ from opposite sides. Fix $\sigma_*$ so close to this time that Lemma~\ref{lem:cut-profile} applies to $C=C(\sigma_*)$, reflecting the horizontal coordinate in all frames if necessary. All limiting bodies for $0\le\sigma\le\sigma_*$ contain $C$ with $0$ in its interior. Hence
\begin{equation}\label{eq:cut-c1}
 \sup_{0\le\sigma\le\sigma_*}
 \|F_{C_j(\sigma)}-F_{C(\sigma)}\|_{C^1(S^1)}\longrightarrow0 .
\end{equation}
Take the real interval $I=[-\delta,\delta]$, with $0<\delta<\min\{\alpha,\pi-\beta\}$, so small that it contains only the vertical zero of $F_B$ and its lines miss both caps removed at $\sigma_*$. Since the earlier caps are smaller,
\[
 F_{C(\sigma)}=F_B\quad\text{on }I\qquad (0\le\sigma\le\sigma_*).
\]

\emph{Away from the vertical.}
On $[\delta,\pi-\delta]$, Lemma~\ref{lem:cut-profile} gives at most one zero of $F_C$. Any such zero lies in $(\alpha,\beta)$ and has positive derivative. The same bound holds for $F_{C_j(\sigma_*)}$ for large $j$ by \eqref{eq:cut-c1}. Indeed, near a zero the derivative stays positive, and on the remaining compact set $|F_C|$ is bounded away from zero.

\emph{Near the vertical.}
On $I$ the limiting zero may be multiple. Instead we follow the two endpoint signs. For large $j$ they persist during $O_jK(t)$ for $0\le t\le t_j$ by $O_j\to O$ and $t_j\to0$, and during $C_j(\sigma)$ for $0\le\sigma\le\sigma_*$ by \eqref{eq:cut-c1}. The function $F_{O_jK}$ has exactly one zero in $I$, shifted by the change of frame. Apply Lemma~\ref{lem:local-zeros} first to the short initial flow and then to the compressed flow starting from $B_j$. The latter has smooth positive even weight $R_j|H_j\nu^\perp|^{-2}$ by the pullback calculation in Theorem~\ref{thm:nesting}. Uniform parabolicity is needed only for each fixed $j$. Thus $F_{C_j(\sigma_*)}$ has at most one zero in $I$, and any such zero is simple.

\emph{Parity.}
Altogether $F_{C_j(\sigma_*)}$ has at most two zeros modulo $\pi$, all simple. Since it changes sign under a half-turn, the number is odd and hence exactly one. By \eqref{eq:exterior-zeros}, $0\notin\Omega(C_j(\sigma_*))$. Yet the remaining CSF from $H_jC_j(\sigma_*)$ shrinks to $0$, so $0\in\mathcal E(C_j(\sigma_*))\subseteq\Omega(C_j(\sigma_*))$ by Theorem~\ref{thm:nesting}. This contradiction proves the realization assertion.

\emph{Size of the exceptional set.}
If $p\in\operatorname{int}\Omega(K)\setminus\mathcal E(K)$, then $g(\cdot;p)$ has infinitely many zeros. At an accumulation point of these zeros, all derivatives of $g(\cdot;p)$ vanish by Taylor's theorem. Since $q_K-p=gv-g_\theta e$, we obtain
\[
 \operatorname{int}\Omega(K)\setminus\mathcal E(K)\subseteq q_K(Z),
 \qquad Z=\{\theta:q_K^{(k)}(\theta)=0\text{ for every }k\ge1\}.
\]
Cover the parameter circle by $O(\delta^{-1})$ intervals of length $\delta$. On any interval meeting $Z$, Taylor's theorem bounds the diameter of its image by $C_k\delta^k$ for each fixed $k$. For $s>0$, choosing $k>1/s$ gives a cover of $q_K(Z)$ whose sum of $s$-powers of diameters is $O(\delta^{ks-1})\to0$.
\end{proof}

\begin{proof}[Proof of Corollary~\ref{cor:analytic}]
For $p\in\operatorname{int}\Omega(K)$, the radial function of $K-p$ is real analytic by transversality and the analytic implicit function theorem. Formula~\eqref{eq:radial-difference} shows that $F_{K-p}$ is real analytic as well. Infinitely many zeros would force it to vanish identically. Its derivative would then give $r_+^{K-p}=r_-^{K-p}$ in all directions, contrary to the absence of central symmetry. Theorem~\ref{thm:finite} gives $p\in\mathcal E(K)$, and Corollary~\ref{cor:closure} gives the remaining inclusions.
\end{proof}

\subsection{Examples of bisection envelopes}\label{sec:example}
The three real analytic examples below illustrate a Jordan curve, interior regular arcs and an interior cusp, respectively.

\smallskip
\noindent\textbf{Construction.}
For a constant half-length $\ell>0$ and a smooth $h$ with $h(\theta+\pi)=-h(\theta)$ put
\[
 q=hv-h'e,\qquad \gamma=-(h+h''),\qquad P=q+\ell e.
\]
Then $q'=\gamma e$ and $P'=\gamma e+\ell v$ has winding number one. If $\ell>\|\gamma'\|_\infty$, then
$\det(P',P'')=\ell^2+\gamma^2-\ell\gamma'>0$,
so $P$ bounds a smooth strictly convex body $K$.
The chord from $P(\theta+\pi)$ to $P(\theta)$ has midpoint $q(\theta)$. Its line has normal velocity $s$ at $q+se$. Since $\int_{-\ell}^{\ell}s\,ds=0$, the area on the left is constant, and a half-turn interchanges the sides. Thus $q=q_K$. Each simple zero of $\gamma$ gives an ordinary cusp, since there $\det(q'',q''')=2(\gamma')^2\ne0$.

\smallskip
\noindent\textbf{Three cusps.}
Take $h=\sin(3\theta)$ and $\ell=30$. Then $\gamma=8\sin(3\theta)$.

\begin{figure}[!htb]
\centering
\includegraphics{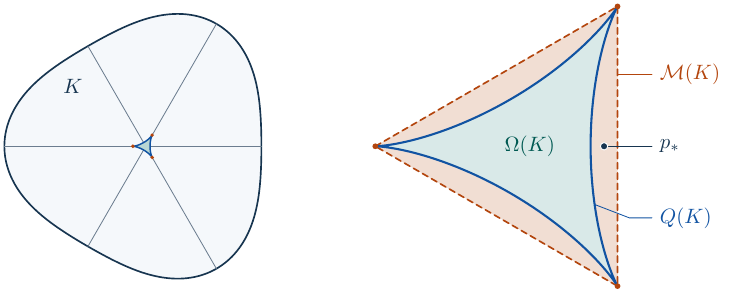}
\caption{Three bisectors and their midpoints (left). The point $p_*$ lies in one of the three orange regions of $\mathcal M(K)\setminus\Omega(K)$ (right).}
\label{fig:deltoid}
\end{figure}

In complex notation $q=-2z-z^{-2}$ for $z=e^{-2i\theta}$. This is
injective on the unit circle, since two distinct preimages $z_1,z_2$
would give $|z_1+z_2|=2$. The resulting three-cusped curve is a
deltoid (Figure~\ref{fig:deltoid}). Its convex hull is the triangle
with vertices $q(0),q(\pi/3),q(2\pi/3)$. Indeed, the real part
$1-2\cos(2\theta)-2\cos^2(2\theta)$ is at most $3/2$, and rotations
through $2\pi/3$ give the other sides.
Since $Q(K)$ is a Jordan curve, $Q(K)=\partial\Omega(K)$. Theorems~\ref{thm:realization} and~\ref{thm:nesting} give $\mathcal E(K)=\mathcal E_{\mathrm{ev}}(K)=\operatorname{int}\Omega(K)$.

Since $\operatorname{Im}q=2\sin(2\theta)(1-\cos(2\theta))$, the only horizontal-axis intersections are $(-3,0)$ and $(1,0)$. Thus $p_*=(5/4,0)$ lies inside $\mathcal M(K)$, but the rightward ray from $p_*$ misses $Q(K)$. Hence $p_*\notin\Omega(K)$ despite $\depth_K(p_*)>1/4$ by Lemma~\ref{lem:bisector-depth}. Neither extinction set is convex, and neither contains $p_*$ even in its closure.

\begin{figure}[!htb]
\centering
\includegraphics{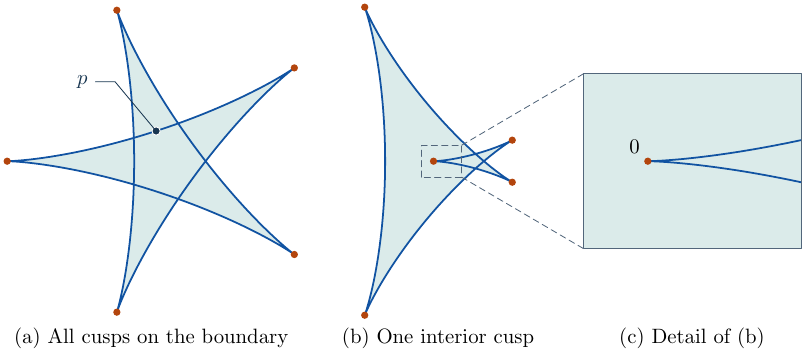}
\caption{Five-cusped envelopes with $\Omega(K)$ shaded and cusps in orange. The point $p$ in (a) is regular. Panel (c) enlarges the interior cusp in (b).}
\label{fig:five}
\end{figure}

\smallskip
\noindent\textbf{Five cusps, all on the boundary.}
Take $h=\sin(5\theta)$ and $\ell=200$. Then $\gamma=24\sin(5\theta)$ and $|q|^2=25-24\sin^2(5\theta)$. All five cusps lie on the circle of radius five enclosing $\Omega(K)$ and hence on its boundary. Yet $p=q(\pi/10)=v(\pi/10)$ is interior (Figure~\ref{fig:five}). Indeed, $g(\cdot;p)$ takes strictly alternating signs at $\pi/10+k\pi/5$ for $k=1,2,3,4$, so \eqref{eq:interior-signs} applies. At any interior point of the envelope, every branch is regular, so the zero associated with each such branch is double by $g_{\theta\theta}=-\gamma\ne0$.

\smallskip
\noindent\textbf{Five cusps, one in the interior.}
Keep $\ell=200$ and take $h=\sin(5\theta)-\tfrac53\sin(3\theta)$. Writing $z=\cos^2\theta$, we have
\[
 h=\tfrac83\sin^3\theta(1-6z),\qquad
 \gamma=\tfrac{16}3\sin\theta(72z^2-64z+7).
\]
Here $|\gamma'|\le160$. The five simple zeros of $\gamma$ modulo $\pi$ occur at $\theta=0$ and at the four angles with $z=z_\pm=(16\pm\sqrt{130})/36$. The cusp $q(0)=0$ is interior. Indeed, $h$ changes sign at three zeros modulo $\pi$, one triple and two simple. Thus \eqref{eq:interior-signs} applies at the origin. For the other four cusps, use
\[
 q_1=-\tfrac83(1-z)(1+8z-24z^2),\qquad
 q_2=\tfrac{16}3\sin^3\theta\cos\theta(12z-7).
\]
On $[0,1]$, $q_1$ attains its minimum at $z_-$ and maximum at $z_+$ by differentiation. Each gives two boundary cusps with nonzero opposite values of $q_2$.

Here three bisectors pass through the interior cusp, and Theorem~\ref{thm:finite} realizes it despite the triple zero. In both five-cusped examples, $\mathcal E(K)=\mathcal E_{\mathrm{ev}}(K)=\operatorname{int}\Omega(K)$ by Corollary~\ref{cor:analytic}.

\FloatBarrier
\appendix

\section{Existence and point extinction for prescribed smooth weights}
\label{app:existence}

\begin{proposition}\label{prop:existence}
Let $a:\R^2\times S^1\times[0,\infty)\to[1,\lambda]$ be smooth.
From each smooth embedded closed convex curve $\partial K_0$,
\eqref{eq:flow} with weight $a(X,\nu,t)$ admits a unique maximal
smooth solution up to reparametrization. It shrinks to a point at a time
\[
 \frac{|K_0|}{2\pi\lambda}\le T\le\frac{|K_0|}{2\pi}.
\]
\end{proposition}

\begin{proof}
\emph{Local existence.}
With $z\in\operatorname{int}K_0$ and $e(\varphi)=(\cos\varphi,\sin\varphi)$,
write $X=z+e^u e(\varphi)$. Then
\begin{equation}\label{eq:radial-app}
 \nu=\frac{e-u_\varphi e'}{\sqrt{1+u_\varphi^2}},\qquad
 u_t=a(X,\nu,t)e^{-2u}
       \left(\frac{u_{\varphi\varphi}}{1+u_\varphi^2}-1\right).
\end{equation}
This scalar equation is locally uniformly parabolic, so short-time
existence and uniqueness follow from \cite[Theorem~1.1]{MM12}.
In a normal parametrization, with arclength $\ell$, the curvature
satisfies $\kappa_t=(a\kappa)_{\ell\ell}+a\kappa^3$.
Since $a$ is smooth along this flow, the strong maximum principle
and total turning $2\pi$ give $\kappa>0$ for $t>0$.
Thus the curves remain embedded and convex, and the bodies are nested.
By \eqref{eq:area}, $T\le |K_0|/(2\pi)$.

\emph{Continuation while the area stays positive.}
If $\lim_{t\uparrow T}|K(t)|>0$, the nested intersection has positive
area and contains a disk. After translation choose $0<r<R$ so that
$B_r(0)\subset K(t)\subset B_R(0)$ for all $t<T$.
In any orthonormal frame the upper graph $y=U(x,t)$ is defined on
$|x|<r$. Concavity and $|U|\le R$ give $|U_x|\le4R/r$ on $|x|\le r/2$.
By \eqref{eq:graph},
\[
 U_t=A U_{xx},\qquad
 A=\frac{a((x,U),\nu,t)}{1+U_x^2},\qquad
 \frac{1}{1+(4R/r)^2}\le A\le\lambda .
\]
The slope $v=U_x$ solves $v_t=(Av_x)_x$. The interior
De Giorgi--Nash--Moser estimate for divergence-form equations
\cite{Lie96}, applied on backward cylinders of fixed radius, bounds
$v$ in $C^{\alpha,\alpha/2}$ on $|x|\le r/3$, $T/4\le t<T$,
for some $\alpha\in(0,1)$.

For $0<s<t<T$, nesting gives $U(\cdot,s)\ge U(\cdot,t)$, and
\eqref{eq:area} yields
\[
 \int_{-r/2}^{r/2}\bigl(U(x,s)-U(x,t)\bigr)\,dx
 \le |K(s)|-|K(t)|\le 2\pi\lambda(t-s).
\]
Averaging over an interval of length $\sqrt{t-s}$ for $t-s$ small
and using the slope bound gives a uniform $1/2$-H\"older estimate in
time on $|x|\le r/3$. Thus $A$ is H\"older continuous there for
$T/4\le t<T$. Interior Schauder estimates \cite{Lie96} and iteration
bound all derivatives of $U$ on $|x|\le r/4$, $T/2\le t<T$.
Finitely many frames suffice. Indeed, take vertical directions
within angle $r/(8R)$ of every radial direction. Each boundary
point then lies on an upper graph with $|x|<r/4$ in one such frame.
The graphs converge smoothly at $T$, and local existence extends
the flow past $T$, a contradiction.

\emph{Point extinction.}
We have $|K(t)|\to0$. Integrating \eqref{eq:area} up to $T$ gives the lower bound on $T$ and
\[
 |K(t)|\le 2\pi\lambda(T-t).
\]
Choose $p\in\bigcap_{t<T}K(t)$ by compactness and nesting. The inward speed is strictly positive for $t>0$, so $K(t')\subset\operatorname{int}K(t)$ whenever $t<t'<T$. In particular $p$ is interior to every $K(t)$.

Choose a parametrization with no tangential velocity and put
\[
 \sigma=\tfrac12\log\frac{T}{T-t},\qquad
 Y=\frac{X-p}{\sqrt{2(T-t)}}.
\]
Then $Y_\sigma=aY_{ss}+Y$ for $0\le\sigma<\infty$, where $s$ denotes arclength along $Y$ and the weight is evaluated along the original flow. These smooth convex embedded curves enclose the origin, their weights satisfy $1/2<a<2\lambda$, and their enclosed areas are at most $\pi\lambda$. This excludes the exponential area growth in the first alternative of Hu and Ma \cite[Theorem~1.1]{HM26}. By the second alternative the normalized curves lie in a fixed annulus centered at the origin. If $R$ is its outer radius, then
\[
 K(t)\subseteq\overline B_{R\sqrt{2(T-t)}}(p).
\]
Thus the flow shrinks to the single point $\Theta=p$.
\end{proof}

\section*{Acknowledgment of AI assistance}
The author's original proof of the chord estimate in Section~\ref{sec:strip} used a strengthened form of the central strip area estimate for the normalized flow in \cite[Lemma~4.1]{HM26}. ChatGPT suggested the heat-cone barrier and found the self-similar family in Section~\ref{sec:shrinker}. The author's investigation of flat triangles without reflection symmetry led to the interpretation of bisecting midpoints as limits of extinction points. ChatGPT identified the monotonicity of their convex hull under the CSF. The idea that the region enclosed by $Q(K)$ should characterize the possible extinction points under affine changes of coordinates also came from the author. ChatGPT also contributed to the inscribed diamond argument in Section~\ref{sec:bounds} and to the limiting depth calculation in Corollary~\ref{cor:triangle}. Its further contributions include the use of the winding number formula and the parabolic zero-number theorem in Section~\ref{sec:affine}, the examples in Section~\ref{sec:example}, the argument using two equal-area cuts in the proof of Theorem~\ref{thm:finite}, the comparison of the affine and even-weight extinction sets in Corollary~\ref{cor:closure} and the sharp supporting-line estimate in Corollary~\ref{cor:width-quarter}. ChatGPT assisted with writing the paper, including the proofs, preparing the figures, performing numerical computations and checking the arguments.

\bibliographystyle{extinction}
\bibliography{references}
\end{document}